\documentclass[11pt,oneside]{amsart}
\usepackage{geometry, bm, color,enumitem}

\usepackage{comment,amssymb,graphicx}
\usepackage{physics}
\usepackage{multicol}

\newtheorem{theorem}{Theorem}[section]
\newtheorem{corollary}[theorem]{Corollary}
\newtheorem{lemma}[theorem]{Lemma}

      \makeatletter
      \def\@setcopyright{}
      \def\serieslogo@{}
      \makeatother      

\begin{document}
   \author{Amin  Bahmanian}
   \address{Department of Mathematics,
  Illinois State University, Normal, IL USA 61790-4520}

\title[Asymptotic Wreath Decompositions]{Asymptotic Wreath Decompositions}

   \begin{abstract}  
Given a cyclic order of $n$ vertices and an integer $s$ with $s\mid n$ and
$1\le s\le h<n$, the sets of $h$ consecutive vertices starting at every $s$th
position form the edges of a (spanning) wreath of stride $s$. The cases
$s=1$ and $s=h$ give a tight Hamiltonian cycle and a perfect matching,
respectively.

For every fixed $h\ge3$ there exists a constant $\gamma_h>0$ such that
the following holds for all sufficiently large $n$. Let $\mathcal G$ be a simple
regular $n$-vertex $h$-uniform hypergraph whose complement has at most
$\gamma_h n$ edges containing any given $(h-1)$-set. Then $\mathcal G$ contains
pairwise edge-disjoint wreaths of prescribed strides
$s_1,\ldots,s_k$ (where $1\le s_i\le h$ and $s_i\mid n$ for each $i$)
whose leave (the spanning subhypergraph consisting of
uncovered edges) is almost regular, meaning that any two of its vertex
degrees differ by at most one, if and only if $\sum_{i=1}^k n/s_i\le |\mathcal G|$, where $|\mathcal G|$ is the number of edges of $\mathcal G$.
Moreover, its almost regular degree function can be prescribed.

More generally, under the same condition on the complement, we allow the
largest and smallest vertex degrees of $\mathcal G$ to differ by at most
$\beta_h n$, where $\beta_h>0$ depends only on $h$. We characterize
packings of prescribed wreaths whose leave has a prescribed almost regular
degree function.
 For complete hypergraphs, our results resolve the conjecture of K\"uhn and Osthus and establish the conjectures of Baranyai and Katona and of Frankl and Bailey--Stevens for every uniformity and all sufficiently large orders.
   \end{abstract}

\maketitle

   \date{\today}

   \maketitle   

\section{Introduction}

Let $1\le h<n$. How many cyclic orders of an $n$-element set can be
chosen so that no set of $h$ consecutive elements occurs in more than
one order? Since each cyclic order contains $n$ such sets, their number
cannot exceed $\left\lfloor\binom{n}{h}/n\right\rfloor$. Can this bound
always be attained?
If $n\mid\binom nh$, attaining the bound is equivalent to covering every
$h$-subset exactly once. For $n\ge5$ and $2\le h\le n-2$, the circle conjecture of
Frankl~\cite{KatonaPC} and Bailey--Stevens~\cite{BaileyStevens} asserts
that this divisibility condition is sufficient.

More generally, can we select intervals of $h$ consecutive vertices,
vary the step between consecutive starting positions from one cyclic
order to the next, and still ensure that no $h$-subset occurs more than once?
Answering a question of Sylvester, Baranyai~\cite{Baranyai1975} proved
that if $h\mid n$, all $h$-subsets can be obtained exactly once using step $h$.
Baranyai and Katona~\cite{Baranyai1975,Katona1991} conjectured that,
more generally, all $h$-subsets can be obtained exactly once using
step $\gcd(n,h)$. K\"uhn and Osthus~\cite[Conjecture~3]{KuhnOsthusBerge}
conjectured that for every $h$ and every step $s$ with $1\le s<h$,
the same is possible for all sufficiently large $n$ whenever
$s\mid n$ and $n/s\mid\binom nh$.
For $h=2$, all these questions are answered by Walecki's classical
constructions from the nineteenth century~\cite{AlspachWalecki}.
We answer these questions for all sufficiently large $n$.
Our results apply more generally to hypergraphs that need not be complete.

Throughout the remainder of the paper, we assume $h\ge3$.
All graphs and hypergraphs are simple unless otherwise specified.
We identify hypergraphs with their edge sets in set notation, so that
$|\mathcal G|$ denotes the number of edges of $\mathcal G$.
A subhypergraph specified by its edge set retains the vertex set of the
original hypergraph unless otherwise specified.
All constants are positive unless otherwise specified.
In an indexed family, members with different indices are counted separately, even if they are equal as sets.
For each positive integer $k$, write $[k]=\{1,\ldots,k\}$, and let
$[0]=\varnothing$.

Let $\mathcal G$ be an $n$-vertex $h$-uniform hypergraph with $h<n$,
and let $s\in[h]$ with $s\mid n$. A spanning subhypergraph $W$ of
$\mathcal G$ is a \emph{wreath of stride $s$} (or an \emph{$s$-wreath}) if there is a cyclic order
$v_0,\ldots,v_{n-1}$ of $V(\mathcal G)$ such that
\[
W=\bigl\{\{v_{js},v_{js+1},\ldots,v_{js+h-1}\}:0\le j<n/s\bigr\},
\]
where the subscripts are taken modulo $n$ and $j$ ranges over the integers.
Since $h<n$, each interval has a unique starting position whose
predecessor is outside the interval. Thus $W$ has $n/s$ distinct edges.

In the original definition of a wreath, one advances in steps of $h$
positions until returning to the starting position. Since $h/\gcd(n,h)$
and $n/\gcd(n,h)$ are relatively prime, the multiples of $h$ modulo $n$
are precisely the multiples of $\gcd(n,h)$. Thus these are exactly the
wreaths of stride $\gcd(n,h)$.

An $h$-wreath is a perfect matching, that is, a collection of edges
partitioning the vertex set.

For $1\le\ell<h$, a \emph{Hamiltonian $\ell$-cycle} has as edges intervals
of $h$ consecutive vertices in a cyclic order that cover all vertices,
with successive edges (in order of their starting positions) meeting in
exactly $\ell$ vertices.

For $n\ge2h$ and $s<h$, an $s$-wreath is precisely a Hamiltonian
$(h-s)$-cycle. Indeed, the gap (number of steps along the cyclic order)
between successive starting positions is at most $h$, since the edges
cover all vertices. For $n\ge2h$, a gap of $q$ gives an intersection of
size $h-q$, so all gaps equal $s$ if and only if all successive
intersections have size $h-s$.
The cases $s=1$ and $s=h-1$ give tight and loose Hamiltonian cycles,
respectively. The restriction $n\ge2h$ matters in both directions.
In general, for $s<h$, successive edges of an $s$-wreath intersect in
$h-s+\max\{0,h+s-n\}$ vertices. Indeed, the second interval overlaps
both the end of the first interval and, if $h+s>n$, its beginning.
For example, on six vertices the two edges of a $4$-uniform $3$-wreath
intersect in two vertices rather than one. Conversely, consider a cyclic
order of eight vertices and the three intervals of length six starting
at positions $0,2,5$. Their complements are pairwise disjoint pairs,
so the intervals cover all vertices and any two intersect in four
vertices. Under the definition of a Hamiltonian $\ell$-cycle given above,
these edges form a Hamiltonian $4$-cycle, but they cannot form a wreath
under any cyclic order, since a wreath on eight vertices cannot have
three edges.

\begin{figure}[htbp]
\centering
\includegraphics[width=\textwidth]{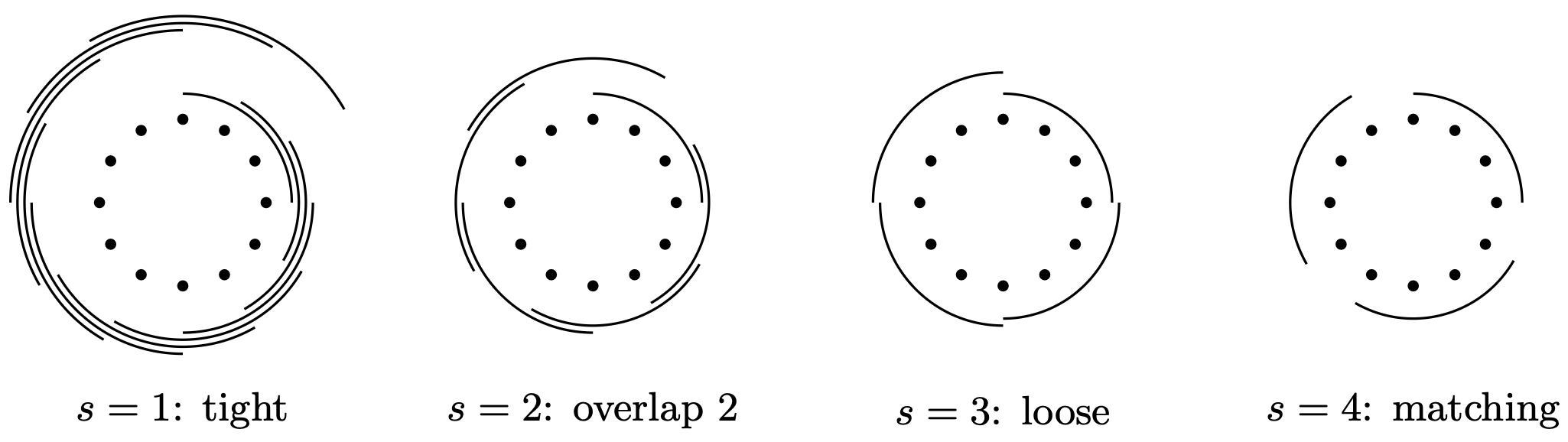}
\includegraphics[width=\textwidth]{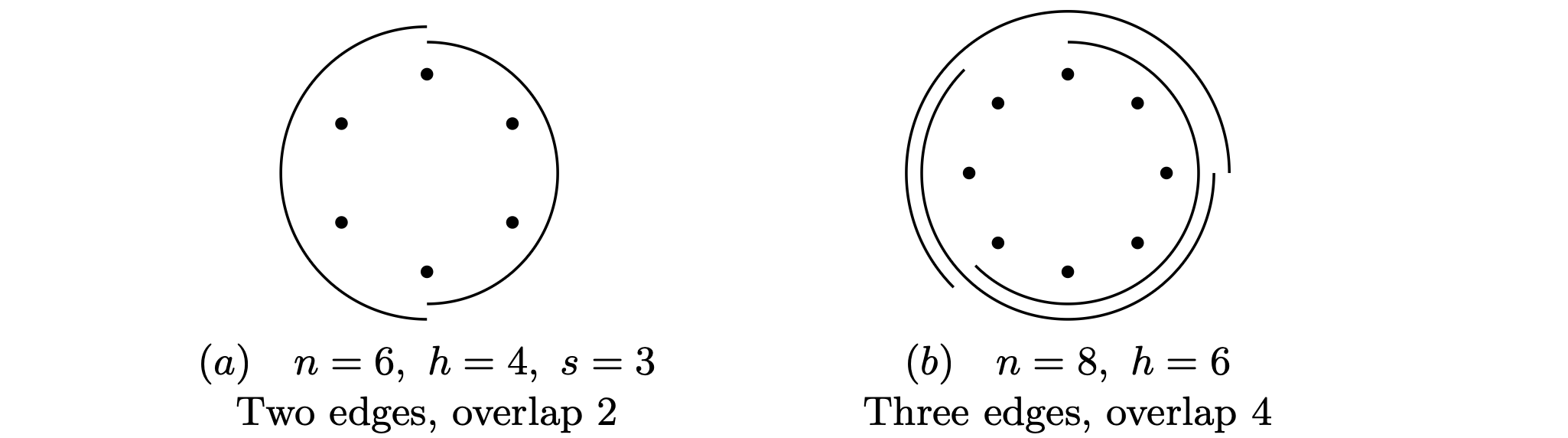}
\end{figure}

A function $f:V(\mathcal G)\to\mathbb N\cup\{0\}$ is \emph{regular}
or \emph{almost regular} if its values are all equal or any two of its
values differ by at most one, respectively. A hypergraph is (almost) regular
if its degree function is (almost) regular. It is \emph{$r$-regular} if every vertex has
degree $r$.

For each $s\in[h]$, let
\[
 a_s=\left\lfloor\frac hs\right\rfloor,\qquad
 b_s=\frac hs-a_s.
\]
Every $s$-wreath is almost regular: exactly $nb_s$ vertices have degree
$a_s+1$ and the remaining vertices have degree $a_s$. In particular,
it is regular if and only if $s\mid h$ (see Lemma~\ref{wrthILemWreathDegrees}).

A \emph{packing} in $\mathcal G$ is a collection of subhypergraphs of $\mathcal G$ with
pairwise disjoint edge sets. The \emph{leave} $\mathcal L$ of a packing is the spanning
subhypergraph of $\mathcal G$ consisting of the edges not covered by the packing.
A packing is a \emph{decomposition} if its leave has no edges.
Given a list $s_1,\ldots,s_k$ (possibly empty) with $s_i\in[h]$ and $s_i\mid n$ for
$i\in[k]$, an
\emph{$(s_1,\ldots,s_k)$-wreath packing} of $\mathcal G$ is a packing of wreaths
$W_1,\ldots,W_k$ in which $W_i$ is an $s_i$-wreath for each $i\in[k]$.
It is an \emph{$(s_1,\ldots,s_k)$-wreath decomposition} if its leave has
no edges.
A necessary condition for such a packing is
\[
\sum_{i\in[k]} \frac{n}{s_i}\le |\mathcal G|.
\]
Under what conditions on $\mathcal G$ is this inequality sufficient?

For a finite set $S$ and a nonnegative integer $j$, let $\binom Sj$ denote the family of all $j$-subsets of $S$.
For $S\subseteq V(\mathcal G)$, let $d_{\mathcal G}(S)$ denote the number of edges of $\mathcal G$
containing $S$. For $v\in V(\mathcal G)$, write $d_{\mathcal G}(v)=d_{\mathcal G}(\{v\})$.
For $1\le j\le |V(\mathcal G)|$, let $\delta_j(\mathcal G)$ and $\Delta_j(\mathcal G)$
be the minimum and maximum of $d_{\mathcal G}(S)$, respectively, over $S\in\binom{V(\mathcal G)}j$.
Write $\delta(\mathcal G)=\delta_1(\mathcal G)$ and $\Delta(\mathcal G)=\Delta_1(\mathcal G)$.
For an $h$-uniform hypergraph, $\delta_{h-1}(\mathcal G)$ and $\Delta_{h-1}(\mathcal G)$
are its minimum and maximum codegrees, respectively.
Let $K_n^h$ denote the complete $n$-vertex $h$-uniform hypergraph.
For an $n$-vertex $h$-uniform hypergraph $\mathcal G$, write
$\overline{\mathcal G}=K_n^h\setminus\mathcal G$ for its complement,
on the same vertex set. Thus
$\delta_{h-1}(\mathcal G)+\Delta_{h-1}(\overline{\mathcal G})=n-h+1$.
Our first result shows that $\sum_{i\in[k]} n/s_i\le |\mathcal G|$ is
sufficient in a regular hypergraph with minimum codegree sufficiently close to $n-h+1$, even when the individual wreaths are not regular.

\begin{theorem}\label{wrthIThmRegularPacking}
There exist constants $\gamma_h,n_h$ such that if $n\ge n_h$,
$s_i\in[h]$ and $s_i\mid n$ for $i\in[k]$, and $\mathcal G$ is a
regular $n$-vertex
$h$-uniform hypergraph with $\Delta_{h-1}(\overline{\mathcal G})\le\gamma_h n$,
then $\mathcal G$ has an $(s_1,\ldots,s_k)$-wreath packing whose leave is almost
regular if and only if $\sum_{i\in[k]} n/s_i\le |\mathcal G|$.
If this inequality holds, the leave can be chosen to have any prescribed
almost regular degree function with sum
$h\bigl(|\mathcal G|-\sum_{i\in[k]} n/s_i\bigr)$.
\end{theorem}

In particular, under the hypotheses of Theorem~\ref{wrthIThmRegularPacking},
if $\mathcal G$ is $r$-regular and $s\in[h]$ with $s\mid n$, the maximum
number of pairwise edge-disjoint $s$-wreaths is
$\lfloor sr/h\rfloor$, since $|\mathcal G|=nr/h$ and each such wreath has $n/s$
edges. Thus $\mathcal G$ admits a decomposition into $s$-wreaths if
and only if $h/\gcd(h,s)\mid r$. In particular, since $h\mid nr$,
$\mathcal G$ always admits a decomposition into wreaths of stride $\gcd(n,h)$.
For $1\le\ell<h$, a decomposition of $\mathcal G$ into Hamiltonian $\ell$-cycles
exists if and only if $(h-\ell)\mid n$ and
$n/(h-\ell)\mid |\mathcal G|$.

For $n\ge n_h$ and $s\in[h]$ with $s\mid n$, Theorem~\ref{wrthIThmRegularPacking}
implies that $K_n^h$ decomposes into $s$-wreaths if and only if
$n/s\mid\binom nh$. By the packing bound above with $s=1$, the upper
bound $\lfloor\binom nh/n\rfloor$ in our opening question is attained.
The decomposition criterion for $s=1$ establishes the conjecture of Frankl
and Bailey--Stevens for sufficiently large $n$, while that for $s<h$
resolves the conjecture of K\"uhn and Osthus in full. Taking
$s=\gcd(n,h)$ establishes the conjecture of Baranyai and Katona for
sufficiently large $n$ as well.

For irregular hypergraphs, the inequality
$\sum_{i\in[k]} n/s_i\le |\mathcal G|$ is no longer sufficient if we
require the leave to be almost regular. For example, let $n\ge2h+2$
and fix a cyclic order of the vertices of $K_n^h$. Delete two distinct
$h$-sets of the vertices in positions $0,2,\ldots,2h$. These sets intersect,
are not intervals of consecutive vertices, and their union omits at
least one vertex. Thus the original cyclic order still gives a tight
Hamiltonian cycle, but the largest and smallest vertex degrees of the
resulting hypergraph differ by two. Removing any collection of tight
Hamiltonian cycles preserves this difference, so the leave cannot be
almost regular.

Let $\mathcal G[U]$ denote the subhypergraph induced
by $U\subseteq V(\mathcal G)$.

For prescribed strides $s_1,\ldots,s_k$, let $w_1,\ldots,w_n$ be obtained
by adding, term by term, the nonincreasing degree sequences of an
$s_1$-wreath, $\ldots$, an $s_k$-wreath, each on $n$ vertices. Thus
\[
 w_j=\sum_{i\in[k]} a_{s_i}+|\{i\in[k]:j\le nb_{s_i}\}|
 \qquad (j\in[n]).
\]
In particular, $w_1\ge\cdots\ge w_n$. On any $j$ vertices, the sum of
the degrees in the union of the wreaths in an $(s_1,\ldots,s_k)$-wreath
packing is at most $\sum_{i\in[j]} w_i$, since this sum adds the $j$
largest degrees of each wreath. Write $x^+=\max\{x,0\}$ for the positive part of $x$.

Suppose $\mathcal G$ has an $(s_1,\ldots,s_k)$-wreath packing whose leave
is almost regular with degree function $f$. Counting
incidences between vertices and edges of the leave, we obtain
\begin{equation}\label{wrthIEqLeaveSize}
 \sum_{v\in V(\mathcal G)}f(v)=h\bigl(|\mathcal G|-\sum_{i\in[k]} n/s_i\bigr).
\end{equation}
For any $z\in\{w_1,\ldots,w_n\}$, let $m$ be the number of vertices
for which $d_{\mathcal G}(v)-f(v)>z$. The sum of $d_{\mathcal G}(v)-f(v)$ over
these vertices is at most the sum of the first $m$ entries of
$w_1,\ldots,w_n$. Subtracting $mz$ and discarding negative terms on the
right, we obtain
\begin{equation}\label{wrthIEqLeaveDegrees}
 \sum_{v\in V(\mathcal G)}(d_{\mathcal G}(v)-f(v)-z)^+
 \le \sum_{j\in[n]}(w_j-z)^+
 \qquad (z\in\{w_1,\ldots,w_n\}).
\end{equation}
Finally, if $f$ takes both values zero and one, the edges of the leave
must form a perfect matching on the vertices where $f$ is one. Hence
\begin{equation}\label{wrthIEqLeaveMatching}
 \text{if $f$ takes both values zero and one, then
 $\mathcal G[\{v\in V(\mathcal G):f(v)=1\}]$ has a perfect matching.}
\end{equation}
We call an almost regular function $f:V(\mathcal G)\to\mathbb N\cup\{0\}$ satisfying
\eqref{wrthIEqLeaveSize}--\eqref{wrthIEqLeaveMatching} \emph{admissible}
for the prescribed strides in $\mathcal G$.

\begin{theorem}\label{wrthIThmGeneralPacking}
There exist constants $\gamma_h,\beta_h,n_h$ such that if $n\ge n_h$,
$s_i\in[h]$ and $s_i\mid n$ for $i\in[k]$, and $\mathcal G$ is an $n$-vertex
$h$-uniform hypergraph with $\Delta_{h-1}(\overline{\mathcal G})\le\gamma_h n$
and $\Delta(\mathcal G)-\delta(\mathcal G)\le\beta_h n$, then for every
almost regular function $f:V(\mathcal G)\to\mathbb N\cup\{0\}$, there is an
$(s_1,\ldots,s_k)$-wreath packing of $\mathcal G$ whose leave has degree function $f$
if and only if $f$ is admissible.
\end{theorem}

The constants $\gamma_h,n_h$ in Theorems~\ref{wrthIThmRegularPacking}
and~\ref{wrthIThmGeneralPacking} can be chosen simultaneously.

None of the conditions for admissibility requires finding a cyclic order for a wreath.
Under \eqref{wrthIEqLeaveSize}, the inequalities \eqref{wrthIEqLeaveDegrees}
say precisely that, on any set of $j$ vertices, the sum of
$d_{\mathcal G}(v)-f(v)$ cannot exceed $\sum_{i\in[j]}w_i$ (see
Section~\ref{wrthISecMainReduction}).
For a decomposition, $f=0$, so only \eqref{wrthIEqLeaveSize} and
\eqref{wrthIEqLeaveDegrees} need to be checked. Section~\ref{wrthISecMainReduction}
shows that the distinct inequalities in \eqref{wrthIEqLeaveDegrees} cannot
in general be omitted, and that \eqref{wrthIEqLeaveMatching} is necessary
even when $\mathcal G$ is almost regular.

\begin{corollary}\label{wrthICorNonregularSingle}
Under the hypotheses on $\mathcal G$ in Theorem~\ref{wrthIThmGeneralPacking},
let $s\in[h]$ with $s\mid n$.
Then $\mathcal G$ has a decomposition into $s$-wreaths if and only if
$k:=s|\mathcal G|/n$ is an integer and
\[
 k\lfloor h/s\rfloor\le d_{\mathcal G}(v)\le k\lceil h/s\rceil
 \qquad(v\in V(\mathcal G)).
\]
\end{corollary}
\begin{proof}
Counting edges and degrees proves necessity. Conversely, take $s_i=s$
for $i\in[k]$ and $f=0$. Then \eqref{wrthIEqLeaveSize} and
\eqref{wrthIEqLeaveMatching} hold, since $f=0$ in the latter. Each $w_j$ is either
$k\lfloor h/s\rfloor$ or $k\lceil h/s\rceil$. For
$z=k\lceil h/s\rceil$, both sides of \eqref{wrthIEqLeaveDegrees} are zero.
For $z=k\lfloor h/s\rfloor$, all terms inside the positive parts are
nonnegative, and both sides equal $h|\mathcal G|-nz$, since
$\sum_{j\in[n]}w_j=hkn/s=h|\mathcal G|$.
Thus $f$ is admissible, and Theorem~\ref{wrthIThmGeneralPacking} gives the
required decomposition.
\end{proof}

So far we have prescribed the degrees of the leave rather than the leave
itself. Let $\mathcal L$ be a prescribed spanning subhypergraph of
$\mathcal G$. An $(s_1,\ldots,s_k)$-wreath packing of $\mathcal G$ with
leave $\mathcal L$ is precisely an $(s_1,\ldots,s_k)$-wreath decomposition
of $\mathcal G\setminus\mathcal L$. If $\mathcal G\setminus\mathcal L$
satisfies the hypotheses of Theorem~\ref{wrthIThmGeneralPacking}, such a
packing exists if and only if \eqref{wrthIEqLeaveSize} and
\eqref{wrthIEqLeaveDegrees} hold with $\mathcal G$ replaced by
$\mathcal G\setminus\mathcal L$ and $f=0$; \eqref{wrthIEqLeaveMatching}
holds automatically.

In particular, if both $\mathcal G$ and $\mathcal L$ are regular and
$\mathcal G\setminus\mathcal L$ satisfies the hypotheses of
Theorem~\ref{wrthIThmRegularPacking}, then such a packing exists if and only if
$\sum_{i\in[k]}n/s_i=|\mathcal G|-|\mathcal L|$.
If their respective degrees are $r$ and $d$, a packing of tight
Hamiltonian cycles with leave $\mathcal L$ exists if and only if
$h\mid r-d$, and attains the maximum possible number of cycles if and only
if $d<h$. More generally, for regular $\mathcal G$ we have
$\Delta(\mathcal G\setminus\mathcal L)-\delta(\mathcal G\setminus\mathcal L)
=\Delta(\mathcal L)-\delta(\mathcal L)$, so the degree condition in
Theorem~\ref{wrthIThmGeneralPacking} is satisfied whenever
$\Delta(\mathcal L)-\delta(\mathcal L)\le\beta_h n$.
The bound on the maximum codegree of the complement of
$\mathcal G\setminus\mathcal L$ holds if
$\Delta_{h-1}(\overline{\mathcal G})+\Delta_{h-1}(\mathcal L)\le\gamma_h n$,
since $\overline{\mathcal G\setminus\mathcal L}=\overline{\mathcal G}\cup\mathcal L$.

For $h=3$, exact decompositions into tight Hamiltonian cycles were
studied by Meszka and Rosa~\cite{MeszkaRosa}. Saengchampa and
Uiyyasathian~\cite{SaengchampaUiyyasathian} gave recursive constructions
for several infinite families of orders. For sufficiently large $n$,
Theorem~\ref{wrthIThmRegularPacking} gives such a decomposition of $K_n^3$
if and only if $3\nmid n$, since $\binom n3/n=(n-1)(n-2)/6$.
If $3\mid n$, deleting any prescribed perfect matching leaves a regular
hypergraph satisfying the hypotheses of the theorem, with degree divisible
by three. The remaining edges thus decompose into tight Hamiltonian cycles,
attaining the maximum possible number $\lfloor(n-1)(n-2)/6\rfloor$.

For sufficiently large even $n$, the maximum number of pairwise edge-disjoint
loose Hamiltonian cycles in $K_n^3$ is $\lfloor(n-1)(n-2)/3\rfloor$.
A decomposition exists if and only if $n\equiv2,4\pmod6$.
If $6\mid n$, deleting any prescribed perfect matching leaves a regular
hypergraph whose number of edges is divisible by $n/2$. By
Theorem~\ref{wrthIThmRegularPacking}, it decomposes into loose Hamiltonian cycles.
This packing is optimal, since the leave has $n/3<n/2$ edges.

The choice $s=\gcd(n,h)$ in the conjecture of Baranyai and Katona has a
natural interpretation. If a spanning regular subhypergraph of $K_n^h$
has positive degree $r$, then $h\mid nr$, so $r$ is a multiple of
$h/\gcd(n,h)$. A wreath of stride $\gcd(n,h)$ attains this smallest
possible positive degree. Moreover, if $s<h$, consecutive edges of an
$s$-wreath meet, so the wreath is connected.

Motivated by the wreath decomposition conjecture, Katona suggested
considering decompositions of complete uniform hypergraphs into spanning
regular factors, each connected if its degree is at least two. Bahmanian~\cite{BahmanianConnected2014} showed that the
necessary degree and divisibility conditions suffice for such a
decomposition. Bahmanian and Johnsen-Yu~\cite{BahmanianJohnsenYu2025}
subsequently obtained conditions for extending partial wreath
decompositions to connected factorizations of larger complete uniform
hypergraphs.

If $\sum_{i\in[k]}n/s_i=\binom nh$, a theorem of
Bahmanian~\cite[Theorem~5.1]{BahmanianConnectedDetachments2026} gives a
decomposition of $K_n^h$ into almost regular spanning subhypergraphs
with $n/s_i$ edges in the $i$th factor, which is connected whenever $s_i<h$,
since then $n/s_i\ge(n-1)/(h-1)$. Each factor has average degree $h/s_i$,
and hence the same degree sequence as an $s_i$-wreath. Theorem~\ref{wrthIThmRegularPacking}
shows that, for sufficiently large $n$, the factors can in fact be chosen
to be wreaths of the prescribed strides. Keevash~\cite{KeevashDesignsII}
also obtained generalizations of Baranyai's theorem in his work on resolvable designs.

A related problem, introduced by Chung, Diaconis and Graham~\cite{CDGUniversal},
is to list all $h$-subsets of an $n$-set as the sets of $h$ consecutive terms of a single
cyclic sequence, each occurring exactly once. Glock, Joos, K\"uhn and
Osthus~\cite{GJKOEuler} proved that such a universal cycle exists for fixed
$h$ and sufficiently large $n$ whenever $h\mid\binom{n-1}{h-1}$.
Such a cyclic sequence is a tight Euler tour, which, unlike a Hamiltonian
cycle, may visit vertices repeatedly.
Bahmanian and Shan~\cite{BahmanianShanEuler} studied Euler tours that visit every vertex: consecutive edges are joined
at a common vertex, with distinct entering and departing vertices in
each edge. They also considered applications to cyclic orders of blocks of designs.

Petr and Turek~\cite{PetrTurekMatrix} approach the conjecture of
Baranyai and Katona through the matrix whose entries count the common
edges of pairs of wreaths of stride $\gcd(n,h)$. They also formulate two
stronger conjectures for $n=2h+1$ using Dyck paths~\cite{PetrTurekDyck}.
This case is beyond
the scope of our results, in which $h$ is fixed and $n$ is sufficiently
large.

\section{Wreaths}\label{wrthISecWreaths}

Throughout the remainder of the paper, paths and Hamiltonian cycles
in hypergraphs are understood to be tight unless otherwise specified.
A path is given by a linear order of at least $h$ distinct vertices, with an edge consisting of each
set of $h$ consecutive vertices. When counting paths with specified vertex
orders, we count distinct orders separately even if their edge sets coincide.
In set operations, we identify a path with its edge set. A hypergraph is
\emph{Hamiltonian decomposable} if it admits a decomposition into Hamiltonian cycles.

We use $\sqcup$ for disjoint unions.

\begin{lemma}\label{wrthILemWreathDegrees}
Let $W$ be an $s$-wreath on $n$ vertices. Then $|W|=n/s$, exactly
$nb_s$ vertices have degree $a_s+1$, and the remaining vertices have
degree $a_s$. In particular, $W$ is regular if and only if $s\mid h$.
Moreover, for every nonempty $S\subseteq V(W)$ with $|S|\le h$,
\[
 d_W(S)\le h-|S|+1.
\]
In particular, $\Delta(W)\le h$ and $\Delta_{h-1}(W)\le2$.
\end{lemma}
\begin{proof}
Since $h<n$, the $n/s$ starting positions of the edges of $W$ give
distinct edges. A vertex belongs to the edges whose starting positions occur in
the $h$ consecutive positions ending at that vertex. The number of
multiples of $s$ in such an interval is either $a_s$ or $a_s+1$.
Since the sum of the degrees is $hn/s$, exactly $nb_s$ vertices have
the higher degree. As $0\le b_s<1$, regularity is equivalent to $b_s=0$,
or $s\mid h$.

Fix a nonempty set $S$ with $|S|\le h$. Let $m_1,\ldots,m_q$ be the
lengths of the maximal nonempty intervals of vertices outside $S$ in
the cyclic order of $W$. The complement in $V(W)$ of any edge containing
$S$ is an interval of length $n-h$ contained in one of these intervals.
Consequently, if no interval has length at least $n-h$, then $d_W(S)=0$.
Otherwise, writing $I=\{i\in[q]:m_i\ge n-h\}$, we obtain
\[
 d_W(S)\le\sum_{i\in I}(m_i-(n-h)+1)
 \le n-|S|-(n-h-1)=h-|S|+1,
\]
since $|I|\ge1$, $n-h-1\ge0$, and $\sum_{i\in I}m_i\le n-|S|$.
\end{proof}

The same bound $d_P(S)\le h-|S|+1$ holds for a path $P$ and every
nonempty $S\subseteq V(P)$ with $|S|\le h$: if the first and last
positions occupied by $S$ are $i$ and $j$, then $j-i\ge |S|-1$, and
there are at most $\max\{0,h-(j-i)\}$ starting positions of edges
containing $S$. Thus a vertex-disjoint collection of paths also has
maximum codegree at most two.

\begin{lemma}\label{wrthILemSplitWreath}
Let $t,s\in[h]$ with $t\mid s$ and $s\mid n$. Every $t$-wreath on $n$
vertices admits a decomposition into $s/t$ $s$-wreaths.
\end{lemma}
\begin{proof}
For each $j\in\{0,t,2t,\ldots,s-t\}$, the edges whose starting positions
are congruent to $j$ modulo $s$ form an $s$-wreath, since there are $n/s$
such positions spaced $s$ apart in the cyclic order. These $s/t$ wreaths
partition the edges of the $t$-wreath.
\end{proof}

Taking $t=1$, we see that a Hamiltonian cycle admits a decomposition
into $s$ $s$-wreaths whenever $s\in[h]$ and $s\mid n$.

\begin{figure}[htbp]
\centering
\includegraphics[width=\textwidth]{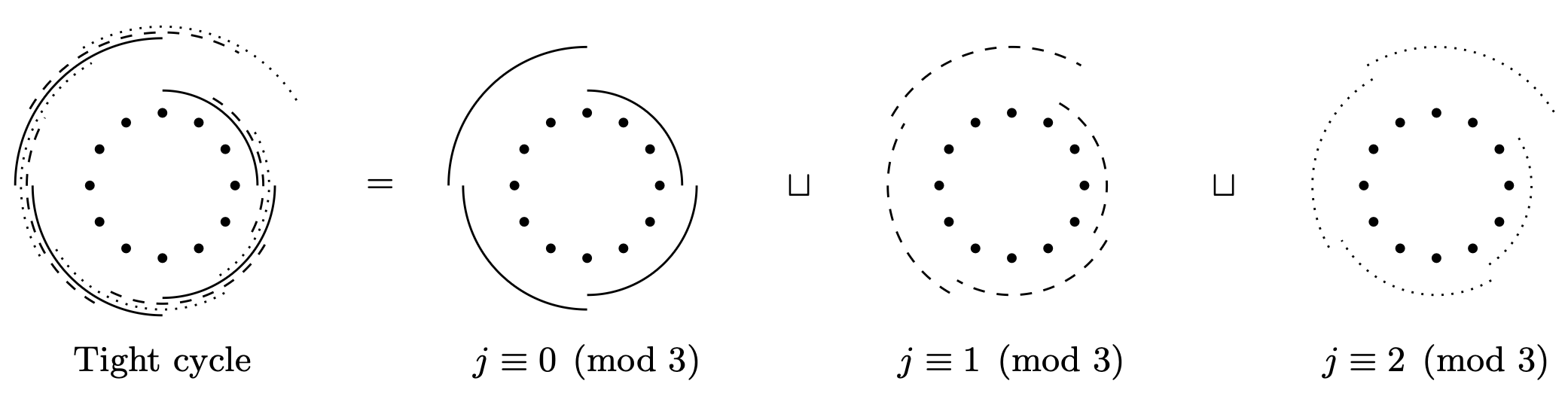}
\end{figure}

Recall the nonincreasing sequence $w_1,\ldots,w_n$ defined in
Section~1 for a prescribed list of strides.

\begin{lemma}\label{wrthILemWreathDegreeAssignment}
Let $s_i\in[h]$ with $s_i\mid n$ for $i\in[k]$, and let
$r_1\ge\cdots\ge r_n$ be nonnegative integers. On a vertex set
$V=\{v_1,\ldots,v_n\}$ with $n>h$, there exist $s_i$-wreaths $W_i$
for $i\in[k]$ such that
$\sum_{i\in[k]}d_{W_i}(v_j)=r_j$ for $j\in[n]$ if and only if
\[
 \sum_{j\in[n]}r_j=\sum_{j\in[n]}w_j,
 \qquad
 \sum_{j\in[m]}r_j\le\sum_{j\in[m]}w_j\quad(m\in[n]).
\]
The wreaths need not have disjoint edge sets.
\end{lemma}
\begin{proof}
If $k=0$, the assertion is immediate from equality of the degree sums.
Let $a=\sum_{i\in[k]}a_{s_i}$, $t_j=r_j-a$ for $j\in[n]$, and
$c_i=nb_{s_i}$ for $i\in[k]$.
By Lemma~\ref{wrthILemWreathDegrees}, the required wreaths exist if and
only if there is a $k\times n$ matrix of zeros and ones with row sums
$c_i$ and column sums $t_j$. An entry one at $(i,j)$ means that $v_j$
has degree $a_{s_i}+1$ in $W_i$; an entry zero means that it has degree
$a_{s_i}$. Each row is realized by relabelling a fixed $s_i$-wreath.

By the formula for $w_j$ in Section~1, the stated inequalities are
precisely
\[
 \sum_{j\in[n]}t_j=\sum_{i\in[k]}c_i,\qquad
 \sum_{j\in[m]}t_j\le\sum_{i\in[k]}\min\{m,c_i\}\quad(m\in[n]).
\]
Here $c_i$ are integers in $[0,n]$ by Lemma~\ref{wrthILemWreathDegrees},
and the $t_j$ are nonincreasing integers. Subtracting the inequality
at $n-1$ from equality at $n$ gives $t_n\ge0$, and the inequality at
$1$ gives $t_1\le k$. Thus all the prescribed sums are in the required
ranges. The Gale--Ryser theorem~\cite{Gale1957,Ryser1957} states that,
for such row and column sums, the displayed conditions are necessary
and sufficient for the existence of the matrix. This proves the assertion.
\end{proof}

In the regular case there is a particularly simple assignment.
If the common required degree is an integer equal to
$\sum_{i\in[k]}h/s_i$, then $\sum_{i\in[k]}nb_{s_i}$ is a multiple
of $n$. In a cyclic order of the vertices, take successive intervals
of lengths $nb_{s_i}$, starting each immediately after the preceding
one ends and omitting intervals of length zero. Every vertex belongs
to the same number of intervals, so prescribing the higher degree
in the corresponding intervals gives the common required degree.
For example, if $h=5$, $4\mid n$ and the strides are $2,4,4$, the
intervals have lengths $n/2,n/4,n/4$. Each vertex belongs to exactly one
interval, so its degree in the three wreaths, counted with multiplicity,
is $2+1+1+1=5$.

We first show how to embed a hypergraph of bounded maximum degree
while respecting given partitions of the vertex sets. The proof uses
the method of Lu and Sz\'ekely~\cite[Theorem~1]{LuSzekely}, extended to
bijections respecting partitions by Kam\v{c}ev, Sudakov and
Volec~\cite[Theorem~2.2]{KSVProduct}. We give a self-contained proof.

\begin{lemma}\label{wrthILemPartitionWreathEmbedding}
Let $\lambda$ be a positive integer and $n\ge2h\lambda$. Let
$\mathcal H$ and $\mathcal G$ be $n$-vertex $h$-uniform hypergraphs with
$\Delta(\mathcal H)\le2h$ and
$\Delta_{h-1}(\overline{\mathcal G})\le n/(32h^2\lambda)$.
Suppose their vertex sets are partitioned into corresponding classes of
equal sizes, and every edge of $\mathcal H$ contains at least two vertices
belonging to classes of size at least $n/\lambda$. Then there is a bijection
from $V(\mathcal H)$ to $V(\mathcal G)$ mapping each class to its
corresponding class and every edge of $\mathcal H$ to an edge of $\mathcal G$.
\end{lemma}
\begin{proof}
Let $\mathcal F=\overline{\mathcal G}$ and choose a uniformly random
bijection $\phi:V(\mathcal H)\to V(\mathcal G)$ mapping each class to
its corresponding class. Equivalently, choose independent uniform bijections
between corresponding classes. Let
\[
 u=\frac{\Delta_{h-1}(\mathcal F)}{n/\lambda-h+1}.
\]
For each edge $e$ of $\mathcal H$ and each bijection $\tau$ from $e$ to
an edge of $\mathcal F$ respecting the classes, call $\phi|_e=\tau$ a bad event.
For a given edge of $\mathcal H$, these events are mutually exclusive.
Expose the images of all but one vertex of the edge, leaving a vertex
in a class of size at least $n/\lambda$ until last. At most
$\Delta_{h-1}(\mathcal F)$ of the at least $n/\lambda-h+1$ available
vertices complete an edge of $\mathcal F$. Thus the sum of the
probabilities of the bad events for this edge is at most $u$.

For a fixed vertex of $\mathcal H$, the sum of the probabilities of
bad events whose assignments involve that vertex is at most $2hu$,
since it lies in at most $2h$ edges. The same bound holds for a fixed
vertex of $\mathcal F$ occurring in the images of the assignments.
Indeed, condition on its preimage. Each of the at most $2h$ edges
containing that preimage has another vertex in a class of size at least
$n/\lambda$. Exposing the image of this other vertex last gives the
same bound $u$ for the conditional probability that the edge is mapped
into $\mathcal F$. Averaging over the preimage gives the bound $2hu$.

Call two distinct bad events neighbors if their assignments have a
common vertex in their domains or a common vertex in their images.
Write $p_E$ for the probability of a bad event $E$. Since each assignment
has $h$ vertices in its domain and $h$ in its image, the sum of $p_E$ and
the probabilities of all its neighbors is at most
\[
 4h^2u\le \frac{8h^2\lambda\Delta_{h-1}(\mathcal F)}{n}\le\frac14,
\]
where $n/\lambda-h+1\ge n/(2\lambda)$.

We claim that conditioning on the avoidance of any collection of
events other than $E$ and its neighbors cannot increase its probability. To see this,
start with the random bijection and impose the assignments of $E$
one at a time. To impose $x\mapsto y$, interchange the images of $x$
and the current preimage of $y$ (doing nothing if $x$ already maps to $y$).
These two vertices are in the same class, and neither has an image
fixed by a preceding assignment of $E$. At each step, the resulting
bijection is uniform among those satisfying the assignments imposed so
far. Indeed, if there are $a$ vertices of that class not fixed at the
preceding step, each possible resulting bijection has exactly $a$
preimages under this operation: interchange the images of $x$ and any
one of those $a$ vertices, including $x$ itself.

If an event other than $E$ and its neighbors occurs before an interchange,
it still occurs afterward: its domain omits $x$ and its image omits $y$, so its domain cannot
contain the current preimage of $y$ either. Consequently, if $A$ is
the event that all of the given events are avoided, then the
probability of $A$ after imposing all the assignments of $E$ is at most
its original probability. That is, $\Pr(A\mid E)\le\Pr(A)$, and Bayes'
formula gives $\Pr(E\mid A)\le p_E$ whenever $\Pr(A)>0$.

We finish with the argument of the Lov\'asz local lemma in
\cite[Lemma~2.1]{KSVProduct}. We prove by induction on $m$ that any $m$
bad events can be avoided with positive probability and that the
conditional probability of any other bad event $E$, given their
avoidance, is at most $2p_E$.
The assertion is immediate for $m=0$. Positivity for $m>0$ follows by
conditioning on the avoidance of $m-1$ of the events and applying the
induction hypothesis to the last one, since $2p_E\le1/2$ for every $E$.
If none of the $m$ events is a neighbor of $E$, the claim proves the desired
bound on the conditional probability. Otherwise, let $A$ be the event that all the nonneighbors of $E$ among
the $m$ events are avoided, and let $B$ be the event that all the neighbors
among them are avoided. The claim gives $\Pr(E\mid A)\le p_E$.
By induction, $\Pr(F\mid A)\le2p_F$ for each of these neighbors $F$,
since fewer than $m$ events are avoided in $A$. Thus
$\Pr(B\mid A)\ge1-2\sum_F p_F\ge1/2$, where the sum is over these
neighbors. Consequently,
$\Pr(E\mid A\cap B)\le\Pr(E\mid A)/\Pr(B\mid A)\le2p_E$.
This completes the induction. In particular, there is a bijection for
which none of the bad events occurs.
\end{proof}

\begin{lemma}\label{wrthILemWreathPrescribedDegrees}
Let $s\in[h]$, $s\mid n$ and $n\ge2h^2$. If $\mathcal G$ is an
$n$-vertex $h$-uniform hypergraph with
$\Delta_{h-1}(\overline{\mathcal G})\le n/(32h^3)$, then any prescribed
set of $nb_s$ vertices of $\mathcal G$ is the set of vertices of degree
$a_s+1$ in some $s$-wreath of $\mathcal G$.
\end{lemma}
\begin{proof}
Take an $s$-wreath $W$ on a separate set of $n$ vertices
and partition its vertices by degree. By Lemma~\ref{wrthILemWreathDegrees},
its maximum degree is at most $h$ and each nonempty class has size
at least $n/h$, since $b_s=0$ or both $b_s$ and $1-b_s$ are at least
$1/s\ge1/h$. Partition $V(\mathcal G)$ into corresponding classes
using the prescribed set, and apply Lemma~\ref{wrthILemPartitionWreathEmbedding}
with $\lambda=h$.
\end{proof}

\section{Reduction to Hamiltonian decompositions}\label{wrthISecMainReduction}

Since every Hamiltonian cycle is $h$-regular, an $r$-regular hypergraph
is Hamiltonian decomposable only if $h\mid r$. The following theorem,
which we prove in Section~\ref{wrthISecAssembly}, gives a sufficient condition.

\begin{theorem}\label{wrthIThmTightDecomposition}
There exist constants $\gamma_h',n_h'$ such that every $r$-regular
$n$-vertex $h$-uniform hypergraph $\mathcal G$ with $n\ge n_h'$,
$\Delta_{h-1}(\overline{\mathcal G})\le\gamma_h' n$ and $h\mid r$
is Hamiltonian decomposable.
\end{theorem}

We deduce Theorems~\ref{wrthIThmRegularPacking} and~\ref{wrthIThmGeneralPacking}
from this theorem. Conversely, Theorem~\ref{wrthIThmTightDecomposition} follows from
Theorem~\ref{wrthIThmRegularPacking} by prescribing $r/h$ Hamiltonian cycles
(the case $r=0$ is immediate).

By Lemma~\ref{wrthILemSplitWreath}, one Hamiltonian cycle decomposes into
$s$ edge-disjoint $s$-wreaths. We select indices $i$ for which we will
construct $W_i$ individually, so that for each $s$ the number of remaining
indices with $s_i=s$ is divisible by $s$. For a decomposition of a regular hypergraph, fewer than $s$ indices
for each stride $s$ suffice. For an irregular hypergraph,
the degrees in the individually constructed wreaths must also account
for the differences between vertex degrees in the given hypergraph.

For this reduction, it is convenient to use an equivalent form of
\eqref{wrthIEqLeaveDegrees}. Suppose that $f$ satisfies \eqref{wrthIEqLeaveSize}, and write $r_1\ge\cdots\ge r_n$
for the values $d_{\mathcal G}(v)-f(v)$ in nonincreasing order. Since
$\sum_{j\in[n]}w_j=h\sum_{i\in[k]}n/s_i$, we have
\[
 \sum_{j\in[n]}r_j=\sum_{j\in[n]}w_j.
\]
For a nonincreasing sequence $x_1,\ldots,x_n$, let
$X_m=\sum_{j\in[m]}x_j$ for $m\in[n]\cup\{0\}$. Then
\[
 \sum_{j\in[n]}(x_j-z)^+=\max_{0\le m\le n}(X_m-mz),
\]
since the maximum is attained by summing the positive terms. Moreover,
$X_m=mz+\sum_{j\in[n]}(x_j-z)^+$ when $m\in[n]$ and $z=x_m$.
We claim that \eqref{wrthIEqLeaveDegrees} is equivalent to
\begin{equation}\label{wrthIEqDegreeSums}
 \sum_{j\in[m]}r_j\le\sum_{j\in[m]}w_j\qquad(m\in[n]).
\end{equation}
If \eqref{wrthIEqDegreeSums} holds, applying the identity above to
$r_1,\ldots,r_n$ and $w_1,\ldots,w_n$ gives \eqref{wrthIEqLeaveDegrees}. Conversely, if \eqref{wrthIEqLeaveDegrees} holds,
then for $m\in[n]$ take $z=w_m$ to obtain
\[
 \sum_{j\in[m]}r_j
 \le mz+\sum_{j\in[n]}(r_j-z)^+
 \le mz+\sum_{j\in[n]}(w_j-z)^+
 =\sum_{j\in[m]}w_j.
\]

\begin{lemma}\label{wrthILemSelectWreaths}
Let $s_i\in[h]$ with $s_i\mid n$ for $i\in[k]$, where $n>h$, and let
$r_1\ge\cdots\ge r_n$ be nonnegative integers satisfying the conditions
of Lemma~\ref{wrthILemWreathDegreeAssignment}. Let $\sigma=r_1-r_n$.
There is a subset $I\subseteq[k]$ with
$|I|\le\binom h2+h\sigma+h$ such that, for each $s\in[h]$, the
number of indices in $[k]\setminus I$ with $s_i=s$ is divisible by $s$.
Writing $q=\sum_{i\in[k]\setminus I}1/s_i$, there exist $s_i$-wreaths
$W_i$ on $V=\{v_1,\ldots,v_n\}$ for $i\in I$ such that
\[
 \sum_{i\in I}d_{W_i}(v_j)=r_j-hq\qquad(j\in[n]).
\]
\end{lemma}
\begin{proof}
For each $s\in[h]$, divide the indices $i$ with $s_i=s$ into groups of
$s$, with fewer than $s$ indices left over. First include in $I$
all the indices left over, at most $\sum_{s\in[h]}(s-1)=\binom h2$.
If fewer than $h\sigma$ indices $i$ with $b_{s_i}>0$ belong to $I$,
include further groups of $s$ indices with $b_s>0$ until at least $h\sigma$ such
indices are in $I$ or all such indices have been selected. Each group
has size at most $h$, so at most $h\sigma+h$ additional indices are
selected. Each remaining group consists of $s$ indices $i$ with $s_i=s$, and $q$
is the number of these groups.

Let $\mu=\sum_{j\in[n]}r_j/n=\sum_{i\in[k]}h/s_i$. The degree
inequalities in Lemma~\ref{wrthILemWreathDegreeAssignment} can be written
as
\begin{equation}\label{wrthIEqCenteredDegreeSums}
 \sum_{j\in[m]}(r_j-\mu)\le
 \sum_{i\in[k]}(\min\{m,nb_{s_i}\}-mb_{s_i})\qquad(m\in[n]).
\end{equation}
We claim these inequalities still hold with $I$ in place of $[k]$ on
the right. If all irregular wreaths are selected, the right sides
are unchanged. Otherwise, each selected irregular wreath contributes
at least $\min\{m,n-m\}/h$, since $1/h\le b_s\le1-1/h$ and
\[
 \min\{m,nb_s\}-mb_s=\min\{(1-b_s)m,b_s(n-m)\}.
\]
There are at least $h\sigma$ such wreaths, so the right side is at
least $\sigma\min\{m,n-m\}$. The left side is at most this quantity,
since $|r_j-\mu|\le\sigma$ and $\sum_{j\in[n]}(r_j-\mu)=0$.

For $j\in[n]$, let $w'_j=\sum_{i\in I}a_{s_i}+|\{i\in I:j\le nb_{s_i}\}|$.
The sum of the average degrees of the selected wreaths is $\mu-hq$.
Thus the inequalities just established say
\[
 \sum_{j\in[m]}(r_j-hq)\le\sum_{j\in[m]}w'_j\qquad(m\in[n]),
\]
with equality at $m=n$. Taking $m=n-1$ and subtracting from equality
at $n$ gives $r_n-hq\ge w'_n\ge0$. If $I=\varnothing$, all required degrees
$r_j-hq$ are therefore zero, as their sum is zero, and the conclusion
holds. Otherwise Lemma~\ref{wrthILemWreathDegreeAssignment} yields the
required wreaths.
\end{proof}

We now prove the case $f=0$ of Theorem~\ref{wrthIThmGeneralPacking}.
We use separate constants for this case, since we shall apply it after
removing a subhypergraph with the prescribed degrees of the leave.

\begin{lemma}\label{wrthILemNonregularExact}
There exist constants $\eta,\varepsilon$ depending only on $h$ such
that, for all sufficiently large $n$, every $n$-vertex $h$-uniform
hypergraph $\mathcal G$ with
$\Delta_{h-1}(\overline{\mathcal G})\le\eta n$ and
$\Delta(\mathcal G)-\delta(\mathcal G)\le\varepsilon n$ has an
$(s_1,\ldots,s_k)$-wreath decomposition, for prescribed strides
$s_i\in[h]$ with $s_i\mid n$ for $i\in[k]$, if and only if
\eqref{wrthIEqLeaveSize} and \eqref{wrthIEqLeaveDegrees} hold with $f=0$.
\end{lemma}
\begin{proof}
Necessity was established in Section~1. For sufficiency, let $\gamma_h'$
be the constant of Theorem~\ref{wrthIThmTightDecomposition}. Choose
\[
 \eta=\min\{\gamma_h'/2,1/(64h^3)\},\qquad
 \varepsilon=\eta/(2h^2).
\]
Take $n$ sufficiently large for Theorem~\ref{wrthIThmTightDecomposition},
with $n\ge2h^2$ and $h(\binom h2+h)\le\eta n/2$.

Order $V(\mathcal G)=\{v_1,\ldots,v_n\}$ so that
$r_j=d_{\mathcal G}(v_j)$ is nonincreasing in $j$ and let
$\sigma=\Delta(\mathcal G)-\delta(\mathcal G)$. By
\eqref{wrthIEqDegreeSums} and \eqref{wrthIEqLeaveSize}, Lemma~\ref{wrthILemSelectWreaths}
applies. Let $I$, $q$ and the degrees of the wreaths $W_i$ for $i\in I$
be as in that lemma. Construct wreaths of the prescribed degrees
successively in $\mathcal G$, avoiding all edges of the wreaths
already constructed. By Lemma~\ref{wrthILemWreathDegrees}, the increase
in the maximum codegree of the complement throughout these constructions
is at most $2|I|\le h|I|$. Moreover,
\[
 h|I|\le h\Bigl(\binom h2+h\sigma+h\Bigr)\le\eta n.
\]
Thus, at each step, the complement of the hypergraph obtained by removing
the edges of the previously constructed wreaths from $\mathcal G$ has maximum codegree
at most $2\eta n\le n/(32h^3)$. Hence
Lemma~\ref{wrthILemWreathPrescribedDegrees} gives pairwise edge-disjoint wreaths with all the prescribed degrees.

After removing these wreaths, the remaining hypergraph is $hq$-regular,
and the maximum codegree of its complement is at most $2\eta n\le\gamma_h' n$.
Theorem~\ref{wrthIThmTightDecomposition} gives a decomposition into $q$
Hamiltonian cycles. For each $s\in[h]$, assign one cycle to each group of $s$
remaining indices with $s_i=s$ and apply Lemma~\ref{wrthILemSplitWreath} to
decompose it into $s$ $s$-wreaths. Together with the individually constructed
wreaths these give the required decomposition.
\end{proof}

\begin{proof}[Proof of Theorem~\ref{wrthIThmGeneralPacking}]
Necessity was established in Section~1. For sufficiency, let
$\eta,\varepsilon$ be the constants in Lemma~\ref{wrthILemNonregularExact}. Let $\lambda=2h^2$ and
$\Lambda=\operatorname{lcm}(1,\ldots,h)$, and choose
\[
 \gamma_h=\min\{\eta/2,1/(32h^2\lambda),1/(32h\Lambda)\},\qquad
 \beta_h=\varepsilon/2.
\]
The restrictions involving $\Lambda$ will also be used in the proof of
Theorem~\ref{wrthIThmRegularPacking}. Take $n_h$ sufficiently large that for
$n\ge n_h$ the lemma applies,
$n\ge\max\{2h\lambda,2\Lambda\}$, $2h\le\eta n/2$, $1\le\varepsilon n/2$, and
$2n\le\binom{\lfloor n/2\rfloor}{h}$ and $h+1\le\binom{\lfloor n/2\rfloor}{h-1}$.

Let $f$ be admissible. We first construct a spanning subhypergraph
$\mathcal L_0$ of $\mathcal G$ with degree function $f-hq$ for some
nonnegative integer $q$, and with maximum degree at most $h+1$.
If $f$ takes the value zero, take $q=0$. For $f=0$, let $\mathcal L_0$
have no edges; otherwise, let it consist of the perfect matching supplied
by \eqref{wrthIEqLeaveMatching}.

Otherwise let $q=\lfloor(\min_{v\in V(\mathcal G)}f(v)-1)/h\rfloor$
and $g(v)=f(v)-hq$ for $v\in V(\mathcal G)$. Then $g$ is almost regular,
$1\le g(v)\le h+1$, and by \eqref{wrthIEqLeaveSize},
\[
 m=\frac1h\sum_{v\in V(\mathcal G)}g(v)
 =|\mathcal G|-\sum_{i\in[k]}n/s_i-qn
\]
is an integer with $n/h\le m<2n$.
We construct an $h$-uniform hypergraph $\mathcal H_0$ on $V(\mathcal G)$
with degree function $g$. Partition the vertices according to the values of $g$.
We require each edge to contain at least two vertices belonging to classes
of size at least $n/\lambda$.
Let $S$ be the nonempty class of size less than $n/\lambda$ if one exists,
and let $S=\varnothing$ otherwise. There is at most one such class since
$g$ is almost regular and $\lambda>2$. Let
$U=V(\mathcal G)\setminus S$ and $p=\sum_{x\in S}g(x)$.
Since $|S|<n/\lambda$, we have $|U|>n/2\ge h$ and
\[
 (h-1)p\le(h^2-1)|S|<|U|\le\sum_{u\in U}g(u)=hm-p,
\]
so $m-p\ge0$.
On $S\cup\{y\}$, where $y$ is a new vertex, take $g(x)$ copies of the
multiset consisting of $x$ and $h-1$ copies of $y$, for each $x\in S$,
and $m-p$ copies of the multiset consisting of $h$ copies of $y$.
Give all edges the same color. Apply the detachment theorem
\cite[Theorem~1.1]{BahmanianConnectedDetachments2026} to replace each
occurrence of $y$ by a vertex of $U$, leaving the vertices in $S$ unchanged.
Since no edge contains more than $|U|$ copies of $y$, the resulting
hypergraph has no repeated vertex in an edge. By condition (F1) of the
theorem, its degrees on $U$ differ by at most one and sum to
$hm-p=\sum_{u\in U}g(u)$; its degrees on $S$ are unchanged.
If $S\ne\varnothing$, $g$ is constant on $U$, so these degrees agree with $g$.
If $S=\varnothing$, relabel the vertices to obtain degree function $g$.
By condition (F3) of the theorem, each edge has multiplicity at most one, since
\[
 g(x)\le h+1\le\binom{|U|}{h-1}\quad(x\in S),\qquad
 m-p<2n\le\binom{|U|}{h}.
\]
Thus the resulting hypergraph $\mathcal H_0$ is simple, and every edge
contains at least $h-1\ge2$ vertices of $U$, each belonging to a class
of size at least $n/\lambda$.

If $f$ is everywhere positive, then $\Delta(\mathcal H_0)\le h+1\le2h$, so applying
Lemma~\ref{wrthILemPartitionWreathEmbedding} to $\mathcal H_0$ and
$\mathcal G$, with the corresponding classes specified by $g$,
gives a spanning subhypergraph $\mathcal L_0$ of $\mathcal G$ with degree
function $g$, as required.

Now let $\mathcal H=\mathcal G\setminus\mathcal L_0$. We have
\[
 \Delta_{h-1}(\overline{\mathcal H})
 \le\gamma_h n+h+1\le\eta n,
 \qquad
 \Delta(\mathcal H)-\delta(\mathcal H)
 \le\beta_h n+1\le\varepsilon n,
\]
since the degrees of $\mathcal L_0$ differ by at most one.
We seek a decomposition of $\mathcal H$ into the prescribed wreaths
and $q$ additional Hamiltonian cycles. By \eqref{wrthIEqLeaveSize},
$|\mathcal H|=\sum_{i\in[k]}n/s_i+qn$. The degree of a vertex $v$ in
$\mathcal H$ is $d_{\mathcal G}(v)-f(v)+hq$, and each entry of the
sequence $w_1,\ldots,w_n$ increases by $hq$ when the additional cycles
are included. Hence the degree inequalities \eqref{wrthIEqDegreeSums}
for this enlarged list hold by admissibility of $f$. By their equivalence
to \eqref{wrthIEqLeaveDegrees}, Lemma~\ref{wrthILemNonregularExact} gives the
required decomposition. Retain the original prescribed wreaths and
let $\mathcal L$ be the union of the additional cycles and $\mathcal L_0$.
Then $\mathcal L$ is the leave and has degree function $f$.
\end{proof}

\begin{proof}[Proof of Theorem~\ref{wrthIThmRegularPacking}]
Let $\Lambda=\operatorname{lcm}(1,\ldots,h)$ and let $\gamma_h,n_h$
be the constants chosen in the proof of Theorem~\ref{wrthIThmGeneralPacking},
so that $\gamma_h\le1/(32h\Lambda)$ and $n\ge n_h\ge2\Lambda$.
Let $\mathcal G$ be $r$-regular and let $M=|\mathcal G|-\sum_{i\in[k]}n/s_i$.
Necessity of $M\ge0$ follows by counting edges. Suppose $M\ge0$ and let $f$ be
any almost regular function on $V(\mathcal G)$ with sum $hM$; such a function
exists by assigning the floor and ceiling of $hM/n$ with multiplicities
determined by the sum.
Write $r_1\ge\cdots\ge r_n$ for the values $r-f(v)$ in nonincreasing order.
By construction \eqref{wrthIEqLeaveSize} holds, so $\sum_{j\in[n]}r_j=\sum_{j\in[n]}w_j$.
Since the integers $r_j$ differ by at most one, for every integer $z$
they are either all at least $z$ or all at most $z$. Hence
\[
 \sum_{j\in[n]}(r_j-z)^+=\bigl(\sum_{j\in[n]}r_j-nz\bigr)^+
 =\bigl(\sum_{j\in[n]}w_j-nz\bigr)^+\le\sum_{j\in[n]}(w_j-z)^+.
\]
Thus \eqref{wrthIEqLeaveDegrees} holds.

If $f$ takes both values zero and one, let
$U=\{v\in V(\mathcal G):f(v)=1\}$, so $|U|=hM>0$. The number
\[
 \Lambda M/n=\Lambda r/h-\sum_{i\in[k]}\Lambda/s_i
\]
is a positive integer, so $|U|\ge hn/\Lambda\ge2h$ and $h\mid |U|$.
The complement of $\mathcal G[U]$ on $U$ has maximum codegree at most
$\gamma_h n\le |U|/(32h^2)$. Lemma~\ref{wrthILemPartitionWreathEmbedding},
with one vertex class and $\lambda=1$, embeds a perfect matching on $|U|$
vertices into $\mathcal G[U]$.
In all cases, \eqref{wrthIEqLeaveMatching} holds, and $f$ is admissible.
Theorem~\ref{wrthIThmGeneralPacking} now gives the packing with the prescribed leave degrees.
\end{proof}

We first determine how many distinct inequalities occur in
\eqref{wrthIEqLeaveDegrees}. The sequence $w_1,\ldots,w_n$ decreases precisely after the positions
$nb_{s_i}$ for which $b_{s_i}>0$. If the $b_{s_i}$ take $t$ distinct
positive values, the sequence has exactly $t+1$ distinct entries, so
\eqref{wrthIEqLeaveDegrees} consists of $t+1$ inequalities. Since
$b_1=b_h=0$, there are at most $h-1$ such inequalities.

The inequalities at $z=w_1$ and $z=w_n$ are equivalent to the upper
and lower bounds, respectively:
\begin{equation}\label{wrthIEqIndividualDegreeBounds}
 w_n\le d_{\mathcal G}(v)-f(v)\le w_1
 \qquad(v\in V(\mathcal G)).
\end{equation}
For $z=w_1$ the right side of \eqref{wrthIEqLeaveDegrees} is zero.
For $z=w_n$, the sums before taking positive parts agree by
\eqref{wrthIEqLeaveSize}, and all the terms on the right are nonnegative. Thus the inequality holds exactly
when all the terms on the left are also nonnegative. If the positive
values of $b_{s_i}$ are all equal, or if there are none, the sequence
has at most two distinct entries, so \eqref{wrthIEqIndividualDegreeBounds}
suffices. In particular, this is always the case for $h=3,4$, since
$s=h-1$ is then the only stride for which $b_s>0$.
For $h=3$, let $t_s$ be the number of indices $i$ with $s_i=s$ for
$s\in[3]$ (so $t_s=0$ if $s\nmid n$). Then these bounds are
\[
 3t_1+t_2+t_3\le d_{\mathcal G}(v)-f(v)\le 3t_1+2t_2+t_3
 \qquad(v\in V(\mathcal G)).
\]
The conditions \eqref{wrthIEqLeaveSize} and \eqref{wrthIEqLeaveMatching}
still apply.

We next show that each distinct inequality in \eqref{wrthIEqLeaveDegrees}
can be the only one that fails, even when $f=0$ and only a bounded number
of edges containing each vertex are missing from $K_n^h$.
Start with any fixed list of strides $s_1,\ldots,s_{k_0}\in[h]$ and take
$n$ to be a sufficiently large multiple of $2h\operatorname{lcm}(1,\ldots,h)$.
Let $d=\binom{n-1}{h-1}$ and add
$d-1-\sum_{i\in[k_0]}\lceil h/s_i\rceil$ perfect matchings to the list of
prescribed wreaths. For the resulting list, $w_1=d-1$ and $w_n\ge d-1-k_0$.

Choose any value $z$ among $w_1,\ldots,w_n$. Increase half the entries equal
to $z$ by one and decrease the other half by one, leaving all other entries
unchanged. This is possible because every distinct value occurs a multiple
of $2h$ times: the sequence can decrease only after positions $nb_{s_i}$,
which are multiples of $2h$. The sum of the entries is unchanged. For every
integer $y\ne z$,
\[
 (z+1-y)^++(z-1-y)^+=2(z-y)^+,
\]
since the two differences on the left are both nonnegative or both
nonpositive. For $y=z$, however, the left side exceeds the right side
by one for each changed pair. Thus if the resulting entries are the
vertex degrees of $\mathcal G$, then
\eqref{wrthIEqLeaveSize} holds with $f=0$, and the only inequality in
\eqref{wrthIEqLeaveDegrees} that fails is the one at $z$. Condition
\eqref{wrthIEqLeaveMatching} holds because $f=0$.

To construct $\mathcal G$, partition the vertices according to the
required degrees. Each nonempty class has size divisible by $h$ and
proportional to $n$: the original class sizes are fixed multiples of
$n$, and each new class is a union of original classes or halves of
the class that was split. For a class of size $m$ and prescribed degree $u$, we have
$0\le d-u\le k_0+2$. Since $h\mid m$ and $m$ is sufficiently large,
$m(d-u)/h$ is an integer between zero and $\binom mh$.
By Baranyai's theorem~\cite{Baranyai1975}, choose $d-u$ edge-disjoint perfect
matchings on this class, forming a $(d-u)$-regular $h$-uniform hypergraph. Delete the edges of these hypergraphs from
$K_n^h$ to obtain $\mathcal G$ with the required degrees. Moreover,
$\Delta(\overline{\mathcal G})\le k_0+2$, so the hypotheses on
$\mathcal G$ in Theorem~\ref{wrthIThmGeneralPacking} hold for sufficiently
large $n$.

For $h\ge5$, the bounds \eqref{wrthIEqIndividualDegreeBounds} can fail to
suffice even when $\Delta(\overline{\mathcal G})\le2$. Indeed, take the
strides $h-1,h-2$ and add $d-4$ perfect matchings. Since
$0<1/(h-1)<2/(h-2)<1$, the three distinct values of $w_j$ are now
$d,d-1,d-2$. Increase half the entries equal to $d-1$ by one and decrease
the other half by one. All required degrees are $d$ or $d-2$, and their sum is unchanged.
Each nonempty class again has size divisible by $h$ and
proportional to $n$. As $0\le d-u\le2$ for each required degree $u$,
the preceding construction using Baranyai's theorem gives
$\mathcal G$ with $\Delta(\overline{\mathcal G})\le2$.
Thus \eqref{wrthIEqLeaveSize} and \eqref{wrthIEqIndividualDegreeBounds} hold
with $f=0$, but the inequality in \eqref{wrthIEqLeaveDegrees} at $z=d-1$
fails. To see the obstruction directly, every vertex of degree $d$
must have degree two in both of the irregular wreaths, since the
perfect matchings contribute $d-4$ to its degree. The $n/(h-1)$ entries originally equal to $d$ are unchanged, and half
the entries originally equal to $d-1$ are now also equal to $d$. Thus
more than $n/(h-1)$ vertices have degree $d$, but only $n/(h-1)$ vertices
can have degree two in the $(h-1)$-wreath, a contradiction.

Finally, the condition \eqref{wrthIEqLeaveMatching} cannot be omitted,
even when $\mathcal G$ is almost regular and
$\Delta(\overline{\mathcal G})\le h+1$. Let $n$ be a sufficiently large
multiple of $h$, let $d=\binom{n-1}{h-1}$, and choose $t\in[h]$ such
that $t\equiv d-1\pmod h$. Since $tn/h$ is an integer at most
$\binom nh$, Baranyai's theorem~\cite{Baranyai1975} gives $t$ edge-disjoint
perfect matchings, whose union is a $t$-regular $h$-uniform hypergraph $\mathcal F$. Choose an edge $U\in\mathcal F$,
which exists since $t\ge1$.
On the $n-h$ vertices outside $U$, we have $h\mid n-h$, $n-h\ge2h$,
and
\[
 \Delta_{h-1}(\mathcal F[V(\mathcal F)\setminus U])\le t\le\frac{n-h}{32h^2}.
\]
Thus Lemma~\ref{wrthILemPartitionWreathEmbedding}, with one vertex class and
$\lambda=1$, gives a perfect matching $\mathcal M$ on those vertices
containing no edge of $\mathcal F$. Let
\[
 \mathcal G=K_n^h\setminus(\mathcal F\sqcup\mathcal M),\qquad q=(d-t-1)/h.
\]
Then $\Delta(\overline{\mathcal G})=t+1\le h+1$ and $q$ is a nonnegative
integer. We have
\[
 d_{\mathcal G}(v)=
 \begin{cases}
 hq+1,&v\in U,\\
 hq,&v\notin U.
 \end{cases}
\]
Summing the degrees gives $|\mathcal G|=qn+1$, and the hypotheses on $\mathcal G$ in
Theorem~\ref{wrthIThmGeneralPacking} hold for sufficiently large $n$.
Prescribe $q$ Hamiltonian cycles and let $f$ be one on $U$ and zero
elsewhere. Then \eqref{wrthIEqLeaveSize} holds, and
$d_{\mathcal G}(v)-f(v)=hq=w_j$ for every vertex $v$ and $j\in[n]$,
so \eqref{wrthIEqLeaveDegrees} holds with equality. But the only possible
edge of the leave is $U$, which is not an edge of $\mathcal G$.
Consequently \eqref{wrthIEqLeaveMatching} fails and the required packing
cannot exist.

\section{Hamiltonian decompositions}\label{wrthISecAssembly}

We prove Theorem~\ref{wrthIThmTightDecomposition} using three results, which
we state in this section and prove in subsequent sections. We first choose
a Hamiltonian decomposable subhypergraph $\mathcal Q$ of $\mathcal G$ with
small maximum codegree. We then pack Hamiltonian cycles in
$\mathcal G\setminus\mathcal Q$, obtaining a leave $\mathcal L$ of small
maximum codegree. Finally, we find $\mathcal B\subseteq\mathcal Q$ such
that both $\mathcal B\sqcup\mathcal L$ and $\mathcal Q\setminus\mathcal B$
are Hamiltonian decomposable.

For graphs, K\"uhn and Osthus~\cite{KuhnOsthusExpanders} established
Hamiltonian decomposition results for regular graphs satisfying expansion
conditions. For hypergraphs, Lo, Piga and Sanhueza-Matamala~\cite{LoPigaSanhueza}
studied decompositions into tight cycles that need not span the vertex set.
Ehard and Joos~\cite{EhardJoosDecompositions} obtained approximate
decompositions into prescribed hypergraphs of bounded maximum degree under
conditions on the number of vertices that extend each of several given
sets to edges. The hypergraphs they pack are much more general than
wreaths, whereas here we seek exact decompositions and prescribed
degrees of the leave. We do not attempt to optimize the
minimum codegree condition in Theorem~\ref{wrthIThmTightDecomposition}. Even for
$h=3$, Piga and Sanhueza-Matamala~\cite[Remark~2.6]{PigaSanhueza3}
give regular hypergraphs of much smaller minimum codegree that admit no
decomposition into tight Hamiltonian cycles.

In this section all hypergraphs are $h$-uniform on a common
vertex set of size $n$. A union of $q$ pairwise edge-disjoint Hamiltonian
cycles is $hq$-regular, including the empty union when $q=0$.

The first lemma provides a hypergraph whose edges can be used to
complete a leave of small maximum codegree to a Hamiltonian decomposable
hypergraph. The hypergraph from which the additional edges are chosen is fixed before the
leave and the edges to be avoided are known.

\begin{lemma}\label{wrthILemExtension}
For each $p$ with $0<p\le1$, there exists a constant $\eta$ depending
only on $h$ and $p$ such that, for all sufficiently large $n$ in terms
of $h$ and $p$, there is
a hypergraph $\mathcal R$ with $\Delta_{h-1}(\mathcal R)\le2pn$ having the
following property. If $\mathcal L$ and $\mathcal F$ are hypergraphs with
$\Delta_{h-1}(\mathcal F\cup\mathcal L)\le\eta n$, then there exists
$\mathcal B\subseteq\mathcal R\setminus(\mathcal F\cup\mathcal L)$ such that
$\mathcal B\sqcup\mathcal L$ is Hamiltonian decomposable.
\end{lemma}

In particular, if $\mathcal L$ is regular of degree divisible by $h$,
then so is $\mathcal B$, by subtracting the degrees of $\mathcal L$
from those of $\mathcal B\sqcup\mathcal L$.

The second lemma extends a hypergraph to one that remains Hamiltonian
decomposable after the deletion of any regular spanning subhypergraph
of the original hypergraph whose degree is divisible by $h$.

\begin{lemma}\label{wrthILemDeletion}
There exist constants $c,C$ depending only on $h$ such that for each
$\alpha$ with $0<\alpha\le c$ and all sufficiently large $n$ in terms of
$h$ and $\alpha$, the following holds. If $\mathcal X$ and $\mathcal F$ have disjoint edge sets and
$\Delta_{h-1}(\mathcal X)+\Delta_{h-1}(\mathcal F)\le\alpha n$, then there is
a hypergraph $\mathcal Q$ containing $\mathcal X$, with
$\mathcal Q\cap\mathcal F=\varnothing$ and
$\Delta_{h-1}(\mathcal Q)\le C\alpha n$, such that
$\mathcal Q\setminus\mathcal B$ is Hamiltonian decomposable for every
regular $\mathcal B\subseteq\mathcal X$ of degree divisible by $h$.
\end{lemma}

Taking $\mathcal B=\varnothing$ shows that $\mathcal Q$ itself is
Hamiltonian decomposable.

Joos, K\"uhn and Sch\"ulke~\cite[Theorem~1.1]{JoosKuhnSchuelke} proved,
in particular, that for each $\varepsilon>0$ and all sufficiently large
$n$, every $r$-regular $n$-vertex $h$-uniform hypergraph $\mathcal G$ with
$h\mid r$ and $\delta_{h-1}(\mathcal G)\ge(1/2+\varepsilon)n$ contains
at least $(1-\varepsilon)r/h$ pairwise edge-disjoint tight Hamiltonian cycles.
For our proof of a Hamiltonian decomposition, however, we need to control the
number of uncovered edges through every $(h-1)$-set, not merely the total
number of uncovered edges. Indeed, starting with a packing of at least
$c_0 n^{h-1}$ Hamiltonian cycles for a fixed $c_0>0$, discard every
cycle containing an edge through a fixed $(h-1)$-set. At most $n-h+1$
cycles are discarded, since they are pairwise edge-disjoint. The fraction
of cycles discarded tends to zero as $n$ tends to infinity, because
$h\ge3$, yet all edges through that set are now uncovered.

The third result bounds the maximum codegree of the leave. The constant
$\xi_h$ is independent of $\varepsilon$.

\begin{theorem}\label{wrthIThmPacking}
There exists a constant $\xi_h$ such that for each $\varepsilon>0$ and
all sufficiently large $n$ (in terms of $h$ and $\varepsilon$), every regular
$n$-vertex $h$-uniform hypergraph $\mathcal G$ with
$\Delta_{h-1}(\overline{\mathcal G})\le\xi_h n$ has a packing of Hamiltonian cycles whose leave $\mathcal L$ satisfies
$\Delta_{h-1}(\mathcal L)\le\varepsilon n$.
\end{theorem}

\begin{proof}[Proof of Theorem~\ref{wrthIThmTightDecomposition}]
Let $c,C$ be the constants in Lemma~\ref{wrthILemDeletion} and let $\xi_h$
be the constant in Theorem~\ref{wrthIThmPacking}. Choose $p$ with
\[
0<p\le\min\{1,c/3,\xi_h/(6C)\}.
\]
Let $\eta$ be the constant in Lemma~\ref{wrthILemExtension} for this choice of
$p$. Choose $\gamma_h'$ with
\[
0<\gamma_h'\le\min\{p,\eta/2,\xi_h/2\}.
\]
Take $n_h'$ sufficiently large that for $n\ge n_h'$ the lower bounds on $n$ in Lemma~\ref{wrthILemExtension} with parameter
$p$, Lemma~\ref{wrthILemDeletion} with $\alpha=3p$, and
Theorem~\ref{wrthIThmPacking} with $\varepsilon=\gamma_h'$ are satisfied.
All the constants chosen here depend only on $h$.

Let $\mathcal G$ satisfy the hypotheses of Theorem~\ref{wrthIThmTightDecomposition}.
Choose $\mathcal R$ as in Lemma~\ref{wrthILemExtension} and let
$\mathcal X=\mathcal R\cap\mathcal G$. Since
\[
\Delta_{h-1}(\mathcal X)+\Delta_{h-1}(\overline{\mathcal G})
\le(2p+\gamma_h')n\le3pn,
\]
Lemma~\ref{wrthILemDeletion}, with $\mathcal F=\overline{\mathcal G}$, gives
$\mathcal X\subseteq\mathcal Q\subseteq\mathcal G$ with
$\Delta_{h-1}(\mathcal Q)\le3Cpn$. Let
$\mathcal H=\mathcal G\setminus\mathcal Q$. Since $\mathcal Q$ is Hamiltonian
decomposable, subtracting its degree from $r$ shows that $\mathcal H$
is regular of degree divisible by $h$. Moreover,
\[
\Delta_{h-1}(\overline{\mathcal H})
\le\Delta_{h-1}(\overline{\mathcal G})+\Delta_{h-1}(\mathcal Q)
\le(\gamma_h'+3Cp)n\le\xi_h n.
\]
Theorem~\ref{wrthIThmPacking} gives a packing of Hamiltonian cycles in $\mathcal H$ whose leave
$\mathcal L$ satisfies $\Delta_{h-1}(\mathcal L)\le\gamma_h' n$. The leave
is regular of degree divisible by $h$, since it is obtained from
$\mathcal H$ by removing edge-disjoint Hamiltonian cycles.

As $\mathcal L$ is disjoint from $\mathcal Q$ and hence from $\mathcal X$,
we have $\mathcal R\setminus(\overline{\mathcal G}\cup\mathcal L)=\mathcal X$.
Furthermore,
\[
\Delta_{h-1}(\overline{\mathcal G}\cup\mathcal L)
\le2\gamma_h' n\le\eta n.
\]
Lemma~\ref{wrthILemExtension} therefore gives $\mathcal B\subseteq\mathcal X$
such that $\mathcal B\sqcup\mathcal L$ is Hamiltonian decomposable.
Since $\mathcal B$ is regular of degree divisible by $h$, Lemma~\ref{wrthILemDeletion}
shows that $\mathcal Q\setminus\mathcal B$ is Hamiltonian decomposable. Finally,
\[
\mathcal G=(\mathcal H\setminus\mathcal L)\sqcup
(\mathcal B\sqcup\mathcal L)\sqcup(\mathcal Q\setminus\mathcal B).
\]
The initial packing decomposes $\mathcal H\setminus\mathcal L$,
and the other two hypergraphs have just been decomposed.
\end{proof}

To prove Lemma~\ref{wrthILemExtension}, we partition the edges of the leave
into matchings and regard each edge as a path on $h$ vertices. We complete
the paths in each matching to a Hamiltonian cycle, using distinct additional
edges. To prove Theorem~\ref{wrthIThmPacking}, following Joos,
K\"uhn and Sch\"ulke~\cite{JoosKuhnSchuelke}, we first choose short paths
and then join them into Hamiltonian cycles. The weighted matching theorem of Ehard, Glock
and Joos~\cite{EGJMatching} allows us to choose these paths using weights
that bound the number of uncovered edges containing each $(h-1)$-set
and the number of paths with specified sets of first or last vertices.
Weight functions on sets of edges in their theorem also control which
vertices are left unused for joining the paths. A random permutation and a perfect matching then complete
the paths to a Hamiltonian cycle, with bounds on the probability that
each edge is used in the completion. These bounds also allow us to
apply the same method repeatedly in the construction of $\mathcal R$
in Lemma~\ref{wrthILemExtension}.

The proof of Lemma~\ref{wrthILemDeletion} rests on a simple interchange.
Consider a path on $2h$ vertices in the order $v_1,\ldots,v_{2h}$.
Interchanging $v_h$ and $v_{h+1}$ changes only the first and last edges:
every other set of $h$ consecutive vertices contains both interchanged
vertices. The first and last $h-1$ vertices of the order are unchanged.
Consequently, if the path occurs as consecutive vertices of a
Hamiltonian cycle, every edge of the cycle meeting but not contained in the path is unchanged. For example, when $h=3$, we have the following two orders, where $abc$
denotes the unordered triple $\{a,b,c\}$ and the changed edges are in
boldface.
\[
\begin{array}{c@{\qquad}cccc}
 a\,b\,c\,d\,e\,f & \boldsymbol{abc}&bcd&cde&\boldsymbol{def}\\
 a\,b\,d\,c\,e\,f & \boldsymbol{abd}&bcd&cde&\boldsymbol{cef}.
\end{array}
\]
The new first and last edges need not belong to a given hypergraph;
we choose the paths so that both orders give paths in that hypergraph.
By combining such interchanges, we obtain collections of paths whose
edges can be changed without changing the first or last $h-1$ vertices
of any path. To compare two subhypergraphs with the same degree vector,
we use Hall's theorem to assign each of their edges to one of its own
vertices so that the numbers assigned to each vertex agree. We use
integral flows to coordinate the choices of the orders of the paths. The paths themselves are constructed
greedily and then completed to Hamiltonian cycles using the preceding
method. Since their ends remain fixed, the edges joining the paths
can be chosen before we know which subhypergraph of $\mathcal X$ is
to be removed. This is the basis of the construction of $\mathcal Q$.

The subsequent sections prove Lemma~\ref{wrthILemExtension},
Theorem~\ref{wrthIThmPacking} and Lemma~\ref{wrthILemDeletion}, starting with
the completion of paths to Hamiltonian cycles.

\section{Completing paths to Hamiltonian cycles}\label{wrthISecRandomCompletion}

All three results stated in Section~\ref{wrthISecAssembly} rely on completing
collections of vertex-disjoint paths to Hamiltonian cycles. We develop
this construction here. The additional edges must belong to a specified
hypergraph $\mathcal H$. Since we shall apply the construction repeatedly,
we need to control the probability of using any given additional edge.

Throughout the remaining sections $h$ is fixed and $n$ is sufficiently
large, and $V$ denotes the common vertex set of size $n$ unless stated otherwise.
We use standard asymptotic notation as the size of the vertex set
tends to infinity; subscripts on $O$, $\Theta$ and $\Omega$ indicate the
parameters on which the implicit constants may depend.

In a cyclic order containing the prescribed paths in their specified vertex
orders, call the positions outside these paths free positions. Once vertices
have been assigned to the free positions, each interval of $h$ positions
not contained in a prescribed path gives a new edge. In the proof of
Lemma~\ref{wrthILemRandomCompletion}, intervals have length $h$ unless another
length is specified.

Write $V(\mathcal P)$ for the union of the vertex sets of paths in a
collection $\mathcal P$, and identify $\mathcal P$ with the union of its edge sets
in set operations. For $A\subseteq V$ and $j\in[h-1]$, let $c_{\mathcal P,j}(A)$
be the number of paths in $\mathcal P$ whose first $j$ vertices belong
to $A$ plus the number of paths in $\mathcal P$ whose last $j$ vertices belong to $A$. A path
may contribute twice.

By Lemma~\ref{wrthILemWreathDegrees} and the observation following its proof,
a Hamiltonian cycle or a vertex-disjoint collection of paths has maximum
codegree at most two.

We use two standard concentration inequalities. For a sum $Z$ of
independent Bernoulli random variables, with $\mu=\mathbb{E} Z$ and
$0<t\le\mu$, the Chernoff bound gives
$\Pr(|Z-\mu|\ge t)\le 2\exp(-t^2/(3\mu))$.
We also use the bounded differences inequality. If a function
of $m$ independent variables changes by at most $c_i$ when only variable
$i\in[m]$ changes, for $t>0$ the probability of a deviation of at least $t$ from its
mean is at most $2\exp(-2t^2/\sum_{i\in[m]}c_i^2)$. For a uniform random
permutation of $m$ entries the same bound with $\sum_{i\in[m]}c_i^2=mc^2$
holds when a transposition changes the function by at most $c$.
Indeed, expose the entries successively. The permutations extending either
of two choices for the next entry correspond bijectively by a transposition, so the conditional
expectations at that step lie in an interval of length at most $c$.
Applying the martingale form of the bounded differences inequality to
these conditional expectations gives the stated bound. This includes
sampling a set of prescribed size without replacement by taking an
initial segment of a uniform permutation.

For an $h$-uniform hypergraph $\mathcal H$, let
$N_{\mathcal H}(S)=\{v\in V\setminus S:S\cup\{v\}\in \mathcal H\}$ for an $(h-1)$-set $S$.
We write $1_{\{C\}}$ for the indicator of a condition $C$, equal to one if $C$ holds and zero otherwise.

Fix $\theta=1/(1000h)$ for the rest of the paper. For $x\ge0$, $(1\pm\theta)x$
denotes a number between $(1-\theta)x$ and $(1+\theta)x$. Given $0<p\le1$ and $U\subseteq V$, we want approximately a fraction $p^t$
of the vertices of $U$ to extend each of $t$ given $(h-1)$-sets to edges of
$\mathcal H$. More precisely, we require that for all distinct
$(h-1)$-subsets $S_1,\ldots,S_t$ of $V$, where $t\in[2h]$,
\begin{equation}\label{wrthIEqCommon}
 |U\cap\bigcap_{j\in[t]} N_{\mathcal H}(S_j)|=(1\pm\theta)p^t|U|.
\end{equation}
We will also need these estimates with a smaller positive relative error bound in place of $\theta$. In particular, the complete hypergraph satisfies
\eqref{wrthIEqCommon} on $V$ with $p=1$ and relative error at most
$\theta/4$ for sufficiently large $n$, since the intersection excludes
only the vertices of $\bigcup_{j\in[t]}S_j$, at most $2h(h-1)$ vertices.
\begin{lemma}\label{wrthILemCommonSampling}
Fix $0<p\le1$. Let $\mathcal G$ be an $n$-vertex $h$-uniform hypergraph on $V$
with $\Delta_{h-1}(\overline{\mathcal G})\le\xi n$, where
$0\le\xi\le\theta/(100h)$. If $\mathcal H$ is obtained by selecting each edge
of $\mathcal G$ independently with probability $p$, then with probability $1-o(1)$
$\mathcal H$ satisfies \eqref{wrthIEqCommon} on $V$ with relative error at most $\theta/4$, and
$\Delta_{h-1}(\mathcal H)\le2pn$. The error $o(1)$ is uniform over all
such $\mathcal G$ and $\xi$ for fixed $h,p$.
\end{lemma}
\begin{proof}
Every common neighbor lies outside $\bigcup_{j\in[t]}S_j$. Of the vertices
outside this union, at most $t\xi n$ fail to extend at least one of the
sets $S_j$ to an edge of $\mathcal G$. Thus the number of common neighbors in $\mathcal G$
lies between $n-t\xi n-O_h(1)$ and $n$. For a common
neighbor $v$, the $t$ edges $S_j\cup\{v\}$ are distinct because the $S_j$
are distinct and none contains $v$. The probability that all these edges are selected is $p^t$.
For distinct common neighbors $v,w$ the corresponding two families of
edges are disjoint. An edge $S_j\cup\{v\}$ contains $v$ as its unique vertex
outside this union, whereas an edge $S_k\cup\{w\}$ contains $w$ as that
unique vertex. Thus the indicators of these events are independent. The mean differs
from $p^t n$ by at most $(2h\xi+O_h(1/n))p^t n$. For sufficiently large $n$ this is at most
$\theta p^tn/16$. The Chernoff bound at deviation $\theta p^tn/8$
gives failure probability $\exp(-\Omega_{h,p}(n))$ for each family.
There are at most $\sum_{t\in[2h]}\binom{n}{h-1}^{t}$ such families,
so a union bound proves the common-neighbor estimates. The maximum
codegree bound follows by taking $t=1$.
\end{proof}

For later use, let $N=\bigcap_{j\in[t]}N_{\mathcal H}(S_j)$ and
$N'=\bigcap_{j\in[t]}N_{\mathcal H\setminus\mathcal F}(S_j)$ for a family
of $t\in[2h]$ distinct $(h-1)$-sets. For $U,W\subseteq V$, let
$D=\max_{j\in[t]}|U\cap N_{\mathcal F}(S_j)|$. Then
\begin{equation}\label{wrthIEqCommonChange}
 \bigl||W\cap N'|-p^t|W|\bigr|
 \le \bigl||U\cap N|-p^t|U|\bigr|+tD+|U\triangle W|,
\end{equation}
where $U\triangle W=(U\setminus W)\cup(W\setminus U)$.
Deleting $\mathcal F$ removes at most $tD$ common neighbors in $U$.
Changing $U$ to $W$ then changes the difference between the common-neighbor
count and $p^t$ times the size of the vertex set by at most
$|U\triangle W|$, since each changed vertex contributes at most one in
absolute value.

To complete prescribed paths, we assign unused vertices to marked
positions by a perfect matching. We need many edge-disjoint perfect
matchings to bound the probability of a particular assignment.

\begin{lemma}\label{wrthILemRobustMatching}
Fix $a>0$ and $b\ge0$. Suppose a bipartite graph with parts $X,Y$ of size $m$
has minimum degree at least $0.9am$, and for each vertex of $X$ all but
at most $b$ other vertices of $X$ have at most $1.1a^2m$ common
neighbors with it.
For sufficiently large $m$ in terms of $a,b$, it contains $\lfloor am/10\rfloor$
edge-disjoint perfect matchings.
\end{lemma}
\begin{proof}
Let $r=\lfloor am/10\rfloor$ and $d=0.8am$. We find the matchings
successively. After deleting fewer than $r$ edge-disjoint perfect
matchings, the remaining bipartite graph has minimum degree at least
$d$, and the bound on common neighbors in $X$ still holds.
For $S\subseteq X$, let $d_S(y)$ count the neighbors of $y\in Y$ in $S$
in this remaining graph. Counting common neighbors of ordered pairs in
$S$ gives
\begin{equation}\label{wrthIEqMatchingSecondMoment}
 \sum_{y\in Y}d_S(y)^2\le 1.1a^2m|S|^2+(b+1)m|S|,
\end{equation}
since at most $(b+1)|S|$ pairs have equal entries or have more than
$1.1a^2m$ common neighbors, and each such pair contributes at most $m$.

Suppose Hall's condition fails for some $A\subseteq X$. Write $N(A)$
for its neighborhood in $Y$, and put $B=Y\setminus N(A)$ and
$C=X\setminus A$. Then $|N(A)|<|A|$ and $|C|<|B|$. There are no
edges between $A$ and $B$. Since the minimum degree is positive,
$A$, $N(A)$, $B$ and $C$ are nonempty. By Cauchy--Schwarz,
\[
 \sum_{y\in Y}d_A(y)^2\ge
 \frac{\bigl(\sum_{y\in N(A)}d_A(y)\bigr)^2}{|N(A)|}
 \ge\frac{d^2|A|^2}{|N(A)|}>d^2|A|.
\]
Every vertex of $B$ has at least $d$ neighbors in $C$, so
\[
 \sum_{y\in Y}d_C(y)^2\ge\sum_{y\in B}d_C(y)^2
 \ge d^2|B|>d^2|C|.
\]
Combining these two inequalities with \eqref{wrthIEqMatchingSecondMoment}
and dividing by $|A|$ and $|C|$, respectively, yields
\[
 d^2<1.1a^2m|A|+(b+1)m,\qquad
 d^2<1.1a^2m|C|+(b+1)m.
\]
Adding and using $|A|+|C|=m$ gives
\[
 1.28a^2m^2=2d^2<1.1a^2m^2+2(b+1)m,
\]
which is impossible for sufficiently large $m$ in terms of $a,b$.
Thus Hall's theorem supplies a perfect matching in the remaining graph.
Repeating the argument gives $r$ edge-disjoint perfect matchings.
\end{proof}

Only the new edges in the completion need to belong to the given hypergraph.
The prescribed paths may have edges outside it. By leaving at least $h$
free positions between successive paths, we ensure that a new edge either
consists entirely of unused vertices or meets exactly one path at one of
its ends. The following lemma bounds the probability of using a given
new edge in terms of these two possibilities.

\begin{lemma}\label{wrthILemRandomCompletion}
Fix $0<p\le1$. There exist $\kappa,K>0$, depending only on $h,p$,
with the following property. Let $\mathcal H$ be an $h$-uniform hypergraph on $V$, and let
$\mathcal P$ be a collection of $q$ vertex-disjoint paths, each with a specified vertex order. The edges of these paths need not
belong to $\mathcal H$. Let $U=V\setminus V(\mathcal P)$ and $N=|U|$.
Suppose $N$ is sufficiently large in terms of $h,p$, $q\le\kappa N$, and $\mathcal H$
satisfies \eqref{wrthIEqCommon} on $U$ for the fixed $p$.

There is a probability distribution on cyclic orders $C$ of $V$ containing the prescribed
paths as ordered intervals, with at least $h$ vertices of $U$ between
successive paths. For $q=0$ the separation condition is vacuous. All new edges belong to $\mathcal H$, and hence $C$
is a Hamiltonian cycle in the union of $\mathcal H$ and the prescribed path edges.
For each $h$-set $e$, the probability that $e$ is a new edge is
at most
\begin{equation}\label{wrthIEqCompletionBound}
 K\bigl(N^{1-h}1_{\{e\subseteq U\}}+
          \sum_{j\in[h-1]}N^{j-h}c_{\mathcal P,j}(e)\bigr).
\end{equation}
The constants and the lower bound on $N$ are independent of the lengths of the paths. All asymptotic estimates in the proof are as $N\to\infty$, uniformly over the prescribed paths.
\end{lemma}
\begin{proof}
We first mark some free positions, then insert the prescribed paths.
After filling the unmarked free positions randomly, we fill the marked
positions simultaneously by a perfect matching between these positions and
the remaining vertices.

Choose $\kappa$ sufficiently small in terms of $h,p$. Let
$N+(h-1)q=hm+u$, where $0\le u<h$. Arrange $m=\Theta_h(N)$ marked
positions cyclically, with $h-1$ unmarked positions between successive marks,
except in one designated gap with $h+u-1$ unmarked positions.
For sufficiently small $\kappa$ and large $N$, we have $2q+1\le m\le N$.
Thus we can choose $q$ of the other gaps, no two consecutive. Replace the $h-1$
unmarked positions in each chosen gap by one prescribed path in its
specified order. Exactly $N$ free positions remain. Between successive
paths there are at least $h+1$ free positions, since at least one
unchosen gap and its two bounding marks separate them.

Consecutive marked positions are at least $h$ positions apart, so no
interval of length $h$ contains two marks. Every interval meeting both a path and a free position contains the mark
immediately before or after that path. Among intervals consisting entirely
of free positions, precisely the $u$ intervals in the designated gap contain
no mark. All other intervals not contained in a prescribed path contain
exactly one mark, and each marked position belongs to $h$ such intervals.

Choose an $m$-subset $R$ of $U$ uniformly at random, and assign $U\setminus R$ uniformly
bijectively to the unmarked free positions. Equivalently, choose a uniform
bijection of $U$ to all free positions and erase the entries at marked
positions. Let $A$ be the event that the vertices in each of the $u$ intervals of free positions containing
no mark form an edge of $\mathcal H$. We place no restriction on
the edges of the prescribed paths. When $u=0$ this event is automatic. Otherwise expose the
vertices in the designated gap in order, without first exposing
$R$. After the first $h-1$
vertices, each of the $u$ successive vertices completes an edge of $\mathcal H$
with conditional probability at least $p/2$. Indeed the next entry is
uniform on the unexposed vertices of $U$, and \eqref{wrthIEqCommon} with
$t=1$ gives at least $(1-\theta)pN-O_h(1)$ vertices that complete the edge. Thus
$\Pr(A)\ge(p/2)^{h-1}$ for large $N$.

For each marked position $i$, let $S_{i,1},\ldots,S_{i,h}$ be the
sets of vertices in the $h$ intervals containing $i$, with position $i$ omitted. The bipartite graph between
the marked positions and $R$ has neighborhoods
$R\cap\bigcap_{j\in[h]} N_{\mathcal H}(S_{i,j})$ at $i$. A perfect matching in this
graph completes all the intervals containing marked positions simultaneously.

Let $a=p^h$. We verify the hypotheses of
Lemma~\ref{wrthILemRobustMatching} in turn, showing that they hold with
probability $1-o(1)$, with $b=O_h(1)$ and uniformly in the paths.

Since $R$ is a uniform $m$-subset of $U$, concentration for sampling
without replacement and \eqref{wrthIEqCommon} show that, with probability
$1-o(1)$, for every family of $t\in[2h]$ distinct $(h-1)$-sets
contained in the union of $U$ and the sets of first and last $h-1$
vertices of the prescribed paths,
\[
 |R\cap\bigcap_{j\in[t]}N_{\mathcal H}(S_j)|=(1\pm2\theta)p^tm.
\]
Indeed, the mean is $(1\pm\theta)p^tm$ and a deviation of at least
$\theta p^tm$ has probability $\exp(-\Omega_{h,p}(N))$. These sets use at
most $N+2(h-1)q=O_h(N)$ vertices, regardless of the lengths of the
prescribed paths. There are therefore polynomially many families in $N$;
all sets arising at marked positions are among them.
The $h$ sets at a marked position are distinct, since the successive
intervals have distinct other positions. The $2h$ sets at two marks
with disjoint surrounding intervals of $2h-1$ positions are also distinct.
Each mark has only $O_h(1)$ other marks with intersecting surrounding
intervals, since marks are at least $h$ positions apart. Hence every
marked position has degree at least $0.9am$, and all but $O_h(1)$ other
marked positions have at most $1.1a^2m$ common neighbors with it.

It remains to bound the degrees on the $R$ side of the bipartite graph.
For this purpose consider every $v\in U$, including vertices outside $R$.
Count the marked positions for which the following two conditions hold:
$v$ does not occur in the $h-1$ positions on either side of the marked position, and
inserting $v$ makes each of the $h$ intervals containing it an
edge of $\mathcal H$. For $v\in R$, this count is its degree in the
bipartite graph.
Ignore the at most $2q$ marked positions whose intervals meet a prescribed
path (the two marks immediately before and after each path). At any other
marked position the vertices in the $h-1$ positions on either side form an ordered sample chosen uniformly without replacement from $U$, avoiding $v$ with probability $1-O_h(N^{-1})$.
Conditional on none of these vertices being $v$, assign $v$ to the marked position. Expose the
$h-1$ entries to its left from left to right, then the $h-1$ entries
to its right in the same direction. The last entry on the left completes
the edge ending at $v$. Each entry on the right completes exactly
one more edge containing $v$. At each of these $h$ steps the other
$h-1$ entries of the interval are known. By \eqref{wrthIEqCommon} for $t=1$,
at least $(1-\theta)pN-O_h(1)$ choices complete an edge, even after
excluding $v$ and the previously exposed entries. The next entry is
uniform among the remaining choices, so the conditional probability of
completing the required edge is at least $(1-2\theta)p$ for large $N$,
regardless of the previously exposed vertices. Including the probability of avoiding $v$ gives the following lower bound on the probability that the position is counted:
\[
 (1-O_h(N^{-1}))(1-2\theta)^h p^h
 \ge (1-O_h(N^{-1}))0.998a.
\]
Here $(1-2\theta)^h\ge1-2h\theta=0.998$.
Choose $\kappa$ so small that $2q\le0.01m$, using $m=\Theta_h(N)$.
By estimating the count for every $v\in U$, we avoid conditioning on $v\in R$.
The expected count for $v$ is therefore at least $0.97am$ for large $N$.
Transposing two entries of the original random bijection changes at
most two unmarked entries. Each such position belongs to at most $h$
intervals, each containing at most one marked position. Thus at most $2h$
of the indicators in this count for $v$ can change.
Bounded differences gives probability $\exp(-\Omega_{h,p}(N))$ of a
count below $0.9am$. A union bound over $v\in U$ gives the minimum
degree on $R$ with probability $1-o(1)$. Together with the estimates on
the marked positions, this proves that the hypotheses of
Lemma~\ref{wrthILemRobustMatching} hold with probability $1-o(1)$.

Condition the original uniform bijection on the event that $A$ holds
and the hypotheses of Lemma~\ref{wrthILemRobustMatching} are satisfied.
By the union bound, the conditioning event has probability at least
$\Pr(A)-o(1)\ge(p/2)^{h-1}/2$ for large $N$. For each such bijection fix
$k=\lfloor am/10\rfloor=\Theta_{h,p}(N)$ edge-disjoint perfect matchings,
and choose one uniformly to fill the marked positions. This gives a
cyclic order containing the prescribed paths with all new edges in $\mathcal H$.

Prescribe $s\in[h]$ distinct vertices of $U$ at $s$ specified free
positions in one interval, of which $\iota\in\{0,1\}$ are marked.
Before conditioning, the probability of the $s-\iota$ unmarked
assignments is $(N-s+\iota)!/N!$. Conditioning increases this by at most
a constant factor, since the conditioning event has probability bounded
below independently of the paths. If $\iota=1$, for each bijection with
the specified unmarked assignments at most one of the $k$ matchings
makes the specified marked assignment, since the matchings are edge-disjoint.
None does if the prescribed vertex is not in $R$. Thus the probability
of all the assignments is
\[
 O_{h,p}(N^{-(s-\iota)}k^{-\iota})=O_{h,p}(N^{-s}).
\]

There are at most $h!$ orders of any specified $h$-set $e$. The vertices in an interval of $h$ free positions can form $e$ only if
$e\subseteq U$, and then with probability
$O_{h,p}(N^{-h})$. There are at most $hN$ such intervals, since each contains
a free position. An interval containing both a free position and a vertex of a
prescribed path meets exactly one such path,
in its first or last $j$ vertices for some $j\in[h-1]$.
For each $j$, a path whose first or last $j$ vertices lie in $e$
gives at most one such interval at the corresponding end. Prescribing its other
$h-j$ vertices, allowing all orders, has probability $O_{h,p}(N^{j-h})$.
Summing the two bounds proves \eqref{wrthIEqCompletionBound}.
\end{proof}

To prove Lemma~\ref{wrthILemExtension}, we next apply this construction
successively, ensuring that the additional edges are distinct and that
their union has small maximum codegree.

\section{Completing several collections of paths}\label{wrthISecSuccessive}

To prove Lemma~\ref{wrthILemExtension}, we partition the leave into matchings
and complete them successively to Hamiltonian cycles, choosing distinct
additional edges whose union has small maximum codegree. The following
lemma bounds the numbers of edges used in several specified sets.

\begin{lemma}\label{wrthILemSuccessiveCounts}
Let $\mathcal A$ be a nonempty indexed family of sets of edges of $K_n^h$,
each consisting of edges containing a fixed $(h-1)$-set (which may depend on the member of $\mathcal A$), with
$|\mathcal A|=n^{O(1)}$. Let $T,\mu\ge0$. Suppose we wish to choose successively hypergraphs
$\mathcal Z_1,\ldots,\mathcal Z_m$, each of maximum codegree at most two.

Suppose that a distribution on a specified set of choices for $\mathcal Z_i$ is
available whenever
\[
 \sum_{j\in[i-1]}|\mathcal Z_j\cap A|\le T\qquad(A\in\mathcal A).
\]
Suppose further that, for every such sequence of previous choices, the
conditional probability that $e\in\mathcal Z_i$ is at most $p_i(e)$,
where the $p_i(e)$ are fixed and satisfy
\[
 \sum_{i\in[m]}p_i(e)\le\mu
\]
for every edge occurring in a member of $\mathcal A$. If
$\mu\max_{A\in\mathcal A}|A|=O(n)$ and, for some fixed $\eta>0$,
\[
 T\ge\mu\max_{A\in\mathcal A}|A|+\eta n,
\]
then, for sufficiently large $n$ in terms of $\eta$ and the constants in
$|\mathcal A|=n^{O(1)}$ and $\mu\max_{A\in\mathcal A}|A|=O(n)$,
choices from these sets can be made such that
\[
 \sum_{i\in[m]}|\mathcal Z_i\cap A|\le T\qquad(A\in\mathcal A).
\]
\end{lemma}
\begin{proof}
Choose the hypergraphs in succession according to the specified distributions,
stopping if any of the counts exceeds $T$. For $A\in\mathcal A$, let
$X_i(A)=|\mathcal Z_i\cap A|$ if a choice is made at step $i$, and let
$X_i(A)=0$ if the process has already stopped. Thus $0\le X_i(A)\le2$,
since all edges of $A$ contain the same $(h-1)$-set. Put
$\beta_i(A)=\sum_{e\in A}p_i(e)$. The conditional expectation of $X_i(A)$ given all previous choices is
at most $\beta_i(A)$: before stopping this follows
by summing the given probability bounds, and after stopping the count is zero.
Also $\sum_{i\in[m]}\beta_i(A)\le\mu|A|$.

For $t>0$ and $0\le x\le2$, convexity gives
$e^{tx/2}\le1+(e^t-1)x/2$. Hence, conditional on the previous choices,
\[
 \mathbb E[e^{tX_i(A)/2}\mid\text{previous choices}]\le
 \exp((e^t-1)\beta_i(A)/2).
\]
Multiplying by $\exp(t\sum_{j\in[i-1]}X_j(A)/2)$, which is fixed by the
previous choices, and taking expectations gives, by induction on $i$,
\[
 \mathbb E\exp\biggl(\frac t2\sum_{i\in[m]}X_i(A)\biggr)
 \le \exp\biggl(\frac{e^t-1}{2}\sum_{i\in[m]}\beta_i(A)\biggr).
\]
Put $M=\mu\max_{A\in\mathcal A}|A|$ and take $t=n^{-1/3}$.
By Markov's inequality and a union bound, the probability that any final
count exceeds $T$ is at most
\[
 |\mathcal A|\exp\bigl(((e^t-1)M-tT)/2\bigr).
\]
Since $T\ge M+\eta n$ and $M=O(n)$, the exponent after taking the logarithm
of this bound is at most
\[
 \log|\mathcal A|-\eta n^{2/3}/2+O(n^{1/3}),
\]
which tends to $-\infty$ because $|\mathcal A|=n^{O(1)}$.
Thus there is an outcome for which all final counts are at most $T$.
The counts never decrease, so the process cannot have stopped on this
outcome. All $m$ choices have therefore been made and satisfy the required
bounds.
\end{proof}

We next apply this argument to completing several collections of
prescribed paths. The collections are indexed separately even if they
coincide, and may be empty. For a multiset $\mathcal C$ of subsets of $V$,
let $d_{\mathcal C}(S)$ count the members containing $S\subseteq V$,
with multiplicity, and let $\Delta(\mathcal C)=\max_{v\in V}d_{\mathcal C}(\{v\})$.

\begin{lemma}\label{wrthILemBatches}
For each $p$ with $0<p\le1$, there exist constants $c,C,\nu>0$ depending
only on $h,p$ such that the following holds for $0<\alpha\le c$ and all
sufficiently large $n$ in terms of $h,p,\alpha$.
Let $\mathcal R$ and $\mathcal F_0$ be hypergraphs on $V$. Suppose
$\mathcal R$ satisfies \eqref{wrthIEqCommon} on $V$ with relative error at most
$\theta/4$, and $\Delta_{h-1}(\mathcal F_0)\le cn$.

Let $q\le\alpha n^{h-1}$ collections of vertex-disjoint prescribed paths
be given, each collection using at most $\nu n$ vertices in total.
Let $\mathcal C$ be the multiset of vertex sets of all individual paths
in these collections, and suppose $d_{\mathcal C}(S)\le\alpha n^{h-|S|}$
for every $S\subseteq V$ with $1\le|S|<h$.

Each collection can be completed to a Hamiltonian cycle in the union
of its prescribed path edges and $\mathcal R\setminus\mathcal F_0$.
The new edges belong to $\mathcal R\setminus\mathcal F_0$ and are distinct
across all collections. Their union $\mathcal Z$ satisfies
$\Delta_{h-1}(\mathcal Z)\le C\alpha n$.
The prescribed path edges need not be distinct across collections.
\end{lemma}
\begin{proof}
Let $\kappa,K$ be the constants of Lemma~\ref{wrthILemRandomCompletion}.
Choose $0<\nu\le1/4$ and $c_0>0$ so small that
$\nu/h\le\kappa(1-\nu)$ and $\nu+4hc_0\le\theta p^{2h}/4$.
After deleting a hypergraph of maximum codegree at most $2c_0n$
from $\mathcal R$ and removing at most $\nu n$ vertices from $V$ to obtain $U$,
the numbers of common neighbors differ from $p^t|U|$ by at most
\[
 (\theta/4)p^tn+4hc_0n+\nu n\le(\theta/2)p^tn\le\theta p^t|U|
 \qquad(t\in[2h]).
\]
Here we applied \eqref{wrthIEqCommonChange} with the original vertex set
$V$, the restricted set $U$, and $D\le2c_0n$. Thus \eqref{wrthIEqCommon} holds on $U$.

For each completion delete $\mathcal F_0$ and all previously chosen
new edges from $\mathcal R$. As long as the previously chosen new edges
have maximum codegree at most $c_0n$ and $\Delta_{h-1}(\mathcal F_0)\le c_0n$,
the preceding estimate applies on the unused vertex set $U$.
Each path has at least $h$ vertices, so there are at most $\nu n/h$
paths in a collection. Since $N=|U|\ge(1-\nu)n$, the choice of $\nu$
ensures that Lemma~\ref{wrthILemRandomCompletion} applies.

Write $\mathcal P_i$ for collection $i\in[q]$. For any $h$-set $e$, its
conditional probability of being a new edge in completion $i$ is bounded by
\[
 p_i(e)=K'\biggl(n^{1-h}+\sum_{j\in[h-1]}n^{j-h}c_{\mathcal P_i,j}(e)\biggr),
\]
where $K'=2^{h-1}K$ suffices since $N\ge n/2$ in \eqref{wrthIEqCompletionBound}.
These bounds depend only on the prescribed paths. Since each path counted
by $c_{\mathcal P_i,j}(e)$ has a $j$-subset of $e$ at one of its ends and
can contribute at most twice, we have
\[
 \sum_{i\in[q]}c_{\mathcal P_i,j}(e)
 \le2\sum_{A\in\binom{e}{j}}d_{\mathcal C}(A)
 \le2\binom hj\alpha n^{h-j}.
\]
Using $q\le\alpha n^{h-1}$, we obtain
\[
 \sum_{i\in[q]}p_i(e)\le K'\biggl(1+2\sum_{j\in[h-1]}\binom hj\biggr)\alpha.
\]
Denote the coefficient of $\alpha$ on the right by $C_1$.
Choose $C=C_1+1$ and then $0<c\le\min\{c_0,c_0/C\}$.
Thus $\Delta_{h-1}(\mathcal F_0)\le cn\le c_0n$ and
$T=C\alpha n\le c_0n$ for $0<\alpha\le c$.

Apply Lemma~\ref{wrthILemSuccessiveCounts} with $\mu=C_1\alpha$ and the sets
$A_S=\{e\in K_n^h:S\subseteq e\}$ for all $(h-1)$-subsets $S$ of $V$.
There are $\binom{n}{h-1}$ such sets and each has at most $n$ members.
Each choice of new edges has maximum codegree at most two by
Lemma~\ref{wrthILemWreathDegrees}. The bound $T$ ensures that the distribution
for the next completion is available, as shown above. Since
$T-C_1\alpha n=\alpha n$, the lemma applies with $\eta=\alpha$ for
fixed $\alpha$ and sufficiently large $n$. Hence all completions
can be chosen with $\Delta_{h-1}(\mathcal Z)\le T$. Their new edges avoid
$\mathcal F_0$ and all previously chosen new edges by construction.
\end{proof}

For Lemma~\ref{wrthILemExtension}, we need collections of paths consisting of
single edges. We give a slightly more general partition result for use
also in the proof of Lemma~\ref{wrthILemDeletion}.

\begin{lemma}\label{wrthILemSmallBatches}
Fix an integer $B\ge1$ and a real number $\nu>0$. For sufficiently large
$n$ in terms of $B,\nu$, let $V$ be an $n$-set. A multiset $\mathcal C$ of nonempty subsets of $V$, each of size at
most $B$, can be partitioned into $O_{B,\nu}(\Delta(\mathcal C))$ collections
of pairwise disjoint sets, each collection using at most $\nu n$ vertices.
\end{lemma}
\begin{proof}
For the empty multiset take no collections. Otherwise, color the
members one at a time, giving intersecting sets different colors.
Each member meets at most $B(\Delta(\mathcal C)-1)$ other members,
counting repeated sets separately, so $B(\Delta(\mathcal C)-1)+1$ colors
suffice. Each color class consists of at most $n$ disjoint nonempty sets.
Split it into collections of at most $\lfloor\nu n/B\rfloor$ sets,
filling each collection except possibly the last. Each collection uses
at most $\nu n$ vertices, and there are at most
$1+n/\lfloor\nu n/B\rfloor=O_{B,\nu}(1)$ collections per color.
\end{proof}

\begin{corollary}\label{wrthICorBoundedPathCompletion}
Fix an integer $B\ge h$ and $0<p\le1$. There exist constants $c_*,C_*>0$
depending only on $h,B,p$ such that the following holds for $0<\alpha\le c_*$
and all sufficiently large $n$ in terms of $h,B,p,\alpha$.
Let $\mathcal R$ and $\mathcal F_0$ be hypergraphs on $V$, where
$\mathcal R$ satisfies \eqref{wrthIEqCommon} on $V$ with relative error at
most $\theta/4$ and $\Delta_{h-1}(\mathcal F_0)\le\alpha n$.
Suppose a finite indexed family of prescribed paths, each on at most $B$
vertices, has multiset $\mathcal C$ of vertex sets satisfying
\[
 d_{\mathcal C}(S)\le\alpha n^{h-|S|}\qquad(1\le |S|<h).
\]
The paths can be partitioned into collections of vertex-disjoint paths
and completed to Hamiltonian cycles. The new edges belong to
$\mathcal R\setminus\mathcal F_0$, are distinct across all completions,
and their union $\mathcal Z$ satisfies $\Delta_{h-1}(\mathcal Z)\le C_*\alpha n$.
\end{corollary}
\begin{proof}
If there are no paths, no completions are needed. Otherwise let $c,C,\nu$
be the constants of Lemma~\ref{wrthILemBatches} for this $p$.
By Lemma~\ref{wrthILemSmallBatches}, the paths can be partitioned into
at most $A\Delta(\mathcal C)\le A\alpha n^{h-1}$ collections of
vertex-disjoint paths, each using at most $\nu n$ vertices, where $A\ge1$
depends only on $B,\nu$. Take $c_*=c/A$ and $C_*=CA$.
Apply Lemma~\ref{wrthILemBatches} with parameter $A\alpha\le c$.
The degree bounds on $\mathcal C$ hold with $A\alpha$ in place of $\alpha$,
and $\Delta_{h-1}(\mathcal F_0)\le\alpha n\le cn$.
The conclusion follows.
\end{proof}

We will also use the following degree bounds. Let $\mathcal H$ be an
$h$-uniform hypergraph on $m\ge h$ vertices and let $S\subseteq V(\mathcal H)$
have size $j<h$. Counting pairs $(T,e)$ with $S\subseteq T\subseteq e$,
$|T|=h-1$ and $e\in\mathcal H$ gives
\[
 (h-j)d_{\mathcal H}(S)=\sum_{\substack{T\supseteq S\\|T|=h-1}}d_{\mathcal H}(T),
\]
since each edge containing $S$ gives $h-j$ choices of $T$.
There are $\binom{m-j}{h-1-j}$ subsets $T$ of $V(\mathcal H)$ of size $h-1$
containing $S$, so
\begin{equation}\label{wrthIEqShadowBounds}
 \frac{\delta_{h-1}(\mathcal H)}{h-j}\binom{m-j}{h-1-j}
 \le d_{\mathcal H}(S)\le
 \frac{\Delta_{h-1}(\mathcal H)}{h-j}\binom{m-j}{h-1-j}.
\end{equation}
In particular, for $m\le n$,
\begin{equation}\label{wrthIEqCoarseShadow}
 d_{\mathcal H}(S)\le\Delta_{h-1}(\mathcal H)n^{h-1-|S|}
 \qquad(0\le|S|<h).
\end{equation}

\begin{proof}[Proof of Lemma~\ref{wrthILemExtension}]
Fix $0<p\le1$ and let $\eta=c_*$ from Corollary~\ref{wrthICorBoundedPathCompletion}
with $B=h$. For sufficiently large $n$, Lemma~\ref{wrthILemCommonSampling}
applied to $K_n^h$ gives a hypergraph $\mathcal R$ with
$\Delta_{h-1}(\mathcal R)\le2pn$ satisfying \eqref{wrthIEqCommon} on $V$
with relative error at most $\theta/4$. Fix this $\mathcal R$ before choosing
$\mathcal L$ or $\mathcal F$.

Let $\mathcal L,\mathcal F$ satisfy $\Delta_{h-1}(\mathcal F\cup\mathcal L)\le\eta n$.
Order each edge of $\mathcal L$ as a prescribed path on $h$ vertices.
By \eqref{wrthIEqCoarseShadow}, the multiset of their vertex sets satisfies
$d_{\mathcal L}(S)\le\eta n^{h-|S|}$ for $1\le |S|<h$.
Apply Corollary~\ref{wrthICorBoundedPathCompletion} with $\alpha=\eta$ and
$\mathcal F_0=\mathcal F\cup\mathcal L$. The new edges form a hypergraph
$\mathcal B\subseteq\mathcal R\setminus(\mathcal F\cup\mathcal L)$ and
are distinct across the cycles. Each edge of $\mathcal L$ occurs in exactly
one prescribed path, so the cycles decompose $\mathcal B\sqcup\mathcal L$.
\end{proof}

\section{Approximate packings of Hamiltonian cycles}\label{wrthISecPacking}

We prove Theorem~\ref{wrthIThmPacking} by choosing collections of short paths
and completing each collection to a Hamiltonian cycle. The paths must
be vertex-disjoint within each collection and edge-disjoint across
collections. To apply Lemma~\ref{wrthILemRandomCompletion} successively,
we also need to control which vertices remain unused and which vertices
occur at the ends of the paths. We use the weighted matching theorem of Ehard, Glock and Joos to
select the paths and control the unused vertices simultaneously.

The auxiliary hypergraph for the matching problem has vertices representing either edges of the given hypergraph or pairs
$(v,i)$, with $v$ a vertex and $i$ the index of a collection of paths.
Each path together with its collection index determines a set of such vertices: it contains the vertices representing the edges of the path and those representing the pairs $(v,i)$ for vertices $v$ of the path in collection $i$.
We will turn these sets into edges of a simple uniform hypergraph. A matching then selects paths satisfying both disjointness conditions. To count the collections in which none of the vertices of a given $h$-set is used, we
shall add edges representing individual unused vertices. This makes it
possible to count such indices by counting sets of $h$ edges in a matching.

We next assign weights to paths using a random tight walk. A tight walk in a hypergraph is a sequence of at least
$h$ vertices in which every $h$ consecutive vertices are distinct and form
an edge of the hypergraph. In an $h$-uniform hypergraph $\mathcal H$ on at most $n$ vertices
with minimum codegree $\Omega(n)$ and $|\mathcal H|=\Theta(n^h)$, start
with an ordered edge chosen uniformly at random and choose each subsequent vertex uniformly
from the neighborhood of the preceding $(h-1)$-set. Thus for $m\ge h$ a walk
$w=(v_1,\ldots,v_m)$ has probability
\[
 w_{\mathcal H}(w)=\frac1{h!|\mathcal H|}\prod_{t\in[m]\setminus[h]}
 \frac1{d_{\mathcal H}(\{v_{t-h+1},\ldots,v_{t-1}\})}=O(n^{-m})
\]
for fixed $m$; other sequences have weight zero. Each consecutive ordered
edge is uniformly distributed: an ordered edge whose first $h-1$ vertices form the set $S$ has
$d_{\mathcal H}(S)$ possible preceding ordered edges, each contributing
$1/(h!|\mathcal H|d_{\mathcal H}(S))$ to its probability. Induction proves
the assertion. For any $j\in[h]$ consecutive positions, choose a containing
interval of length $h$. Since each edge containing a specified $j$-set
$A$ has $j!(h-j)!$ orders placing $A$ in the specified positions, the
probability that those positions have vertex set $A$ is
\[
 \frac{d_{\mathcal H}(A)}{\binom hj |\mathcal H|}.
\]
For a specified ordered edge at any fixed interval, at most
$\binom m2 n^{m-h-1}$ walks repeat a vertex if $m>h$: choose two equal
positions (at least one outside the interval) and then all but one of the unspecified
entries. Their weight is $O(n^{-h-1})$, an $O(n^{-1})$ fraction of the
weight $1/(h!|\mathcal H|)$; for $m=h$ no repeats are possible.

Thus restricting to paths loses at most an $O(n^{-1})$ fraction of the
weight for each specified ordered edge, and, by summing over the orders
in a containing interval, also for a specified $j$-set in any fixed interval of $j$ consecutive positions,
$j\in[h]$. All constants are uniform for fixed $h,m$ and the
codegree and edge-count bounds.

\begin{lemma}\label{wrthILemInitialPathSelection}
Fix $0<\delta<1/4$, $0<\tau<1/20$, $0<p\le1$ and an integer $m>2h$, where
$5\tau<\theta p^{2h}\delta/16$. Let $\mathcal H,\mathcal R$ be $h$-uniform hypergraphs on $n$ vertices, with $\mathcal H$ of
minimum codegree at least $n/2$ and $\mathcal R$ satisfying \eqref{wrthIEqCommon} on $V$
with relative error at most $\theta/4$. Let $q$ be a positive integer such that
$hq\le d_{\mathcal H}(v)\le (1+5\tau)hq$ for all $v\in V$.

For sufficiently large $n$, there are sets $U_1,\ldots,U_q$ of vertices with
$|U_i|=(\delta+o(1))n$, on each of which $\mathcal R$ satisfies \eqref{wrthIEqCommon}
with relative error at most $\theta/2$, and collections
$\mathcal P_1,\ldots,\mathcal P_q$ of paths. For every $i\in[q]$, $\mathcal P_i$ consists of vertex-disjoint paths
on $m$ vertices in $\mathcal H[V\setminus U_i]$, each with a specified vertex order,
and the collections are pairwise edge-disjoint. Moreover, $U_i=V\setminus V(\mathcal P_i)$. We have
\begin{align*}
 |\{i\in[q]:e\subseteq U_i\}|&\le(\delta^h+5h\tau+o(1))q\quad(|e|=h),\\
 \sum_{i\in[q]}\sum_{j\in[h-1]}n^{j-h}c_{\mathcal P_i,j}(e)&\le 4/m
 \quad(|e|=h).
\end{align*}
The hypergraph consisting of the edges of $\mathcal H$ not belonging to any of
the collections has maximum codegree at most
$(\delta+5\tau+(h-1)/m+o(1))n$.
All errors are uniform for the fixed parameters.
\end{lemma}
\begin{proof}
By \eqref{wrthIEqShadowBounds} with $j=1$ and the degree bounds,
$q=\Theta_h(n^{h-1})$ and
$nq\le |\mathcal H|\le(1+5\tau)nq$. Put $\rho=1-\delta$. Since we aim to cover about $\rho n$ vertices in each
collection and each path covers $m$ vertices, give each
path $P$ on $m$ vertices in $\mathcal H$, with its specified vertex order, weight
$a_P=\rho n w_{\mathcal H}(P)/m$. Summing the preceding random walk
probabilities over the $m$ vertex positions and the $m-h+1$ edge
positions, respectively, gives
\begin{align*}
 \sum_{P:v\in V(P)}a_P&=(1-O(n^{-1}))\frac{\rho n d_{\mathcal H}(v)}{h|\mathcal H|},\\
 \sum_{P:e\in P}a_P&=(1-O(n^{-1}))\frac{\rho n(m-h+1)}{m|\mathcal H|}
 \quad(e\in\mathcal H).
\end{align*}
Here restricting walks to paths loses at most an $O(n^{-1})$ fraction
of the weight at each position, and no vertex or edge occurs twice in a
path. The factors $1-O(n^{-1})$ lie between $1-C/n$ and one for a fixed
constant $C$. Also $a_P=O(n^{1-m})$; the total weight of paths containing
$k$ specified vertices is $O(n^{1-k})$, since at most $m^k n^{m-k}$ paths
contain them for $k\le m$ (and none for $k>m$).

For each $i\in[q]$ and each ordered path $P$, associate the set
$A(P,i)=(V(P)\times\{i\})\sqcup P$, regarding vertex-index pairs and
edges of $\mathcal H$ as elements of disjoint sets. Give this indexed set
weight $a_P$. The sum of weights of the sets containing $(v,i)$ is
$b(v)=\sum_{P:v\in V(P)}a_P$, independent of $i$. Since the total probability
of walks that are paths is $1-O(n^{-1})$ (sum the estimate for each ordered
edge at the first $h$ positions), summing the weights of all paths
gives
\[
 \sum_{v\in V}b(v)=m\sum_P a_P=\rho n+O(1),\qquad
 b(v)=\rho\pm(5\tau+o(1)).
\]
The second estimate follows from the vertex-weight formula and the bounds
on $d_{\mathcal H}(v)$ and $|\mathcal H|$: the ratio
$nd_{\mathcal H}(v)/(h|\mathcal H|)$ lies between $(1+5\tau)^{-1}$
and $1+5\tau$. In particular $1-b(v)\ge\delta-5\tau-o(1)$ is bounded
below by a positive constant, by the hypothesis on $\tau$. The weight at the vertex representing any
$e\in\mathcal H$ is
\[
 q\sum_{P:e\in P}a_P=(1-O(n^{-1}))\frac{\rho nq(m-h+1)}{m|\mathcal H|},
\]
which is at most $\rho$ and at least $(1-O(n^{-1}))\beta$, where
$\beta=\rho(m-h+1)/(m(1+5\tau))$.
For any two distinct elements of $(V\times[q])\sqcup\mathcal H$,
the sum of weights of the indexed sets containing both is $O(n^{-1})$. Indeed, two pairs $(v,i)$
and $(u,j)$ have weight zero if $i\ne j$, and weight $O(n^{-1})$
if $i=j$, since then $u\ne v$. A pair $(v,i)$ and an edge of
$\mathcal H$ prescribe at least $h$ vertices at a fixed index, giving
weight $O(n^{1-h})$. Two distinct edges of $\mathcal H$ prescribe
at least $h+1$ vertices; summing over all $q=O(n^{h-1})$ indices gives
weight $qO(n^{-h})=O(n^{-1})$. Here we used the bound $O(n^{1-k})$
on the weight of paths containing $k$ specified vertices.

We now use Theorem~1.3 of Ehard, Glock and Joos~\cite{EGJMatching}.
In this theorem, for a nonnegative function $\omega$ on the $\ell$-subsets
of the edge set of a hypergraph $\mathcal K$ and any subfamily $F$ of its
edges, put $\omega(F)=\sum_{A\in\binom F\ell}\omega(A)$, and write
$\omega(\mathcal K)$ for the sum over all $\ell$-subsets of its edge set.
When $\ell=1$, we identify a singleton set of edges with its sole edge,
so that $\omega$ is a weight function on individual edges. For $1\le j\le\ell$, put
\[
 \|\omega\|_j=\max_{B\in\binom{\mathcal K}j}
 \sum_{\substack{A\in\binom{\mathcal K}\ell\\B\subseteq A}}\omega(A).
\]
The function must vanish on sets of edges that are not matchings. For fixed
integers $r\ge2$ and $L\ge1$, and a real number $0<d<1$, put $\zeta=d/(50L^2r^2)$. If $\mathcal K$ is
$r$-uniform with maximum degree at most $D$, at most $D^{1-d}$ edges
through each pair of distinct vertices, and at most $\exp(D^{\zeta^2})$ edges,
then for sufficiently large $D$ (depending on $r,L,d$)
there is a matching $M$ satisfying
\[
 \omega(M)=(1\pm D^{-\zeta})\omega(\mathcal K)/D^\ell
\]
for all specified functions on $\ell$-subsets, $1\le\ell\le L$, provided there
are at most $\exp(D^{\zeta^2})$ functions for each $\ell$ and
$\omega(\mathcal K)\ge D^{j+d}\|\omega\|_j$ for every $1\le j\le\ell$.

There are at most $qn^m\le n^{m+h-1}$ pairs $(P,i)$, since
$hq\le d_{\mathcal H}(v)\le \binom{n-1}{h-1}$. Take
$D=n^{m+h+1}$, $d=1/(2(m+h+1))$, $r=2m-h+2$, and $L=h$. Form a simple $r$-uniform hypergraph
$\mathcal K$ as follows. For each $(P,i)$, make
$\lfloor Da_P\rfloor$ copies of $A(P,i)$, adjoining a different
new vertex to each copy. Since $|A(P,i)|=m+(m-h+1)=r-1$, the resulting
edges have size $r$. We refer to each such edge as an edge representing $(P,i)$. At each $(v,i)$, add
as many edges as needed to bring its degree to $D$, each consisting of
$(v,i)$ and $r-1$ new vertices that occur in no other edge. Denote the
set of these edges by $B(v,i)$. Rounding down the numbers of copies reduces
the degree of any $(v,i)$ by at most $D/n^2$ from $Db(v)$, so
\[
 |B(v,i)|/D=1-b(v)+O(n^{-2}),
\]
and these ratios are bounded away from zero. All new vertices used in
the construction are distinct.
Each $(v,i)$ has degree $D$; each vertex representing an edge of $\mathcal H$
has degree at most $D$ by the bound on its total path weight, and each
new vertex has degree one. Two vertices of $(V\times[q])\sqcup\mathcal H$ occur together
only in edges representing paths, so the number of edges containing both is at most $D$ times the corresponding
sum of weights, namely $O(D/n)$. A pair containing a new vertex has
degree at most one. Since $D^d=\sqrt n$, both bounds are at most
$D^{1-d}$ for large $n$. There are at most $(n^{m+h-1}+nq)D$ edges, since $a_P\le1$, so the
number of edges is polynomial in $n$.

We first specify the following nonnegative weight functions on individual
edges of $\mathcal K$:
\begin{itemize}
 \item for each $i\in[q]$ and each set $T$ equal to $V$ or to
 $\bigcap_{j\in[t]}N_{\mathcal R}(S_j)$ occurring in
 \eqref{wrthIEqCommon}, the weight $|V(P)\cap T|$ on an edge
 representing $(P,i)$ (zero on all other edges);
 \item for each $v$, the function equal to one on edges meeting
 $\{v\}\times[q]$ and zero on all other edges;
 \item for each $(h-1)$-set $S$, the number of edges of $P$ containing $S$
 on an edge representing $(P,i)$ (zero on all other edges);
 \item for each $h$-set $e$, the weight
 $g_e(P,i)=\sum_{j\in[h-1]}n^{j+1-h}c_{\{P\},j}(e)$ on an edge
 representing $(P,i)$ (zero on all other edges).
\end{itemize}
All these functions $f$ are bounded by a constant depending only on $h,m$: a path has $m$ vertices and $m-h+1$ edges, and $c_{\{P\},j}(e)\le2$ with $n^{j+1-h}\le1$.
Let $f_0$ be the function in the first item with $i=1$ and $T=V$.
Before rounding down the numbers of copies, its total weight divided
by $D$ is $m\sum_P a_P=\rho n+O(1)$. Rounding changes this quantity by
at most $mn^{m+h-1}/D=O(n^{-2})$, so $f_0(\mathcal K)/D=\rho n+O(1)$.
Some of the functions $f$ may have total weight too small to satisfy
the hypothesis of the theorem. Instead, apply the theorem to $f+f_0$
for each such function (and for the other functions as well), and to
$f_0$ itself. All are
bounded by a constant on individual edges and have total weight at least
$f_0(\mathcal K)=\Theta(nD)$. Thus their total weight exceeds
$D^{1+d}$ times their maximum weight for large $n$, as $D^d=\sqrt n$.

For each $h$-set $e\subseteq V$, also specify a function $\omega_e$ on
sets of $h$ edges of $\mathcal K$. It is one on sets consisting, for some
common index $i$, of one edge from each $B(v,i)$ with $v\in e$, and zero
otherwise. Each such set is a matching because the pairs $(v,i)$ are
distinct and the other vertices of these edges occur nowhere else. Since $|B(v,i)|=\Theta(D)$,
\[
 \omega_e(\mathcal K)=\sum_{i\in[q]}\prod_{v\in e}|B(v,i)|
 =\Theta(qD^h),\qquad \|\omega_e\|_j\le D^{h-j}\quad(1\le j\le h).
\]
For the second bound, any fixed set of $j$ edges with a nonzero
contribution determines the index $i$ and $j$ distinct vertices of $e$.
There are at most $D$ choices for each of the remaining $h-j$ edges.
Since $q=\Theta_h(n^{h-1})$ and $D^d=\sqrt n$, the ratio $q/D^d$ tends
to infinity, so $\omega_e(\mathcal K)\ge D^{j+d}\|\omega_e\|_j$ for
large $n$. There are polynomially many specified functions: in particular
there are at most $\sum_{t=1}^{2h}\binom n{h-1}^{t}$ choices of the
common neighborhoods for each index $i$. Thus both exponential bounds
in the theorem hold. Apply the theorem to obtain a single matching $M$
for all the specified functions. For each of the original functions $f$
on individual edges, subtract the estimate for $f_0(M)$ from that for
$(f+f_0)(M)$ and apply the triangle inequality to the two errors. This gives
\[
 \left|f(M)-f(\mathcal K)/D\right|
 \le D^{-\zeta}(2f_0(\mathcal K)/D+f(\mathcal K)/D)
 =o(n+f(\mathcal K)/D),
\]
since $f_0(\mathcal K)/D=O(n)$.
Let $\mathcal P_i$ consist of the paths $P$ for which $M$ contains an edge
representing $(P,i)$, and put $U_i=V\setminus V(\mathcal P_i)$. Since $M$ is a
matching, the paths within each collection are vertex-disjoint, and no
edge of $\mathcal H$ occurs twice.

The functions in the first item count the vertices in $T\setminus U_i$
when summed over $M$.
Rounding down the numbers of copies changes the total weight divided
by $D$ by at most $O(n^{m+h-1}/D)=O(n^{-2})$ for any of the bounded weight functions above that vanish on the additional edges.
For the functions in the first item, the sum of weights divided by $D$ before rounding is
$\sum_P a_P|V(P)\cap T|=\sum_{v\in T}b(v)\le n$,
by counting the contribution of each vertex of $T$ separately. Hence
\[
 |T\setminus U_i|=\sum_{v\in T}b(v)+o(n).
\]
Taking $T=V$ gives $|U_i|=(\delta+o(1))n$; taking $T$ to be a common
neighborhood gives $|T\cap U_i|=\delta|T|\pm(5\tau+o(1))n$.
As $|T|=(1\pm\theta/4)p^t n$, $t\le2h$, and
$5\tau<\theta p^{2h}\delta/16$, the difference from $p^t|U_i|$ is at most
$(\theta/4)p^t\delta n+(5\tau+o(1))n+o(n)$, giving relative error
at most $\theta/2$ for large $n$.

Summed over $M$, the functions in the second item count the covered pairs $(v,i)$ for
a fixed $v$ (no edge contains two such pairs). The sum of such a function
on $\mathcal K$ is $qD$, since every $(v,i)$ has degree $D$. Hence only
$o(n+q)=o(q)$ of these pairs are uncovered by $M$, as $h\ge3$ and $q=\Theta_h(n^{h-1})$. Except at these indices,
$v\in U_i$ if and only if an edge
of $B(v,i)$ belongs to $M$. For a given $h$-set $e$, the union of the
exceptional indices over its $h$ vertices has size $o(q)$. At every other
index, $e\subseteq U_i$ holds exactly when $M$ contains one edge from
each $B(v,i)$ with $v\in e$, which contributes one to $\omega_e(M)$. Thus
\begin{align*}
 |\{i:e\subseteq U_i\}|&\le \omega_e(M)+o(q)\\
 &=(1+o(1))\sum_{i\in[q]}\prod_{v\in e}(1-b(v)+O(n^{-2}))+o(q)\\
 &\le (\delta^h+5h\tau+o(1))q.
\end{align*}
The last inequality uses that for factors in $[0,1]$ the difference
of two products is bounded by the sum of the differences of the factors.

Summed over $M$, the functions in the third item count edges of $\mathcal H$
containing $S$ that belong to the selected paths. Each vertex representing
an edge of $\mathcal H$ has total path weight at least
$(1-O(n^{-1}))\beta$ and at most one. Summing over the $d_{\mathcal H}(S)\le n$
edges through $S$, and using the rounding and matching estimates, gives
at least $\beta d_{\mathcal H}(S)-o(n)$ covered edges. Thus the number
left uncovered through $S$ is at most
\[
 (1-\beta)d_{\mathcal H}(S)+o(n)
 \le (\delta+5\tau+(h-1)/m+o(1))n,
\]
where $1-\beta\le\delta+5\tau+(h-1)/m$, by applying
$1-xyz\le(1-x)+(1-y)+(1-z)$ to the three factors
$1-\delta$, $1-(h-1)/m$ and $(1+5\tau)^{-1}$ in $\beta$.
Finally, for a $j$-set $A$, count the first and last $j$ vertices of a
path separately. The random walk formula gives
\[
 \sum_P a_P c_{\{P\},j}(A)\le
 \frac{2\rho n d_{\mathcal H}(A)}{m|\mathcal H|\binom hj}
 \le \frac{2d_{\mathcal H}(A)}{mq\binom hj},
\]
where we used $|\mathcal H|\ge nq$ and $\rho\le1$.
Since $c_{\{P\},j}(e)=\sum_{A\in\binom ej}c_{\{P\},j}(A)$,
we may sum the preceding bound over the $j$-subsets of $e$ and over
the $q$ indices. Rounding down the numbers of copies can only decrease
the total weight. Using
$d_{\mathcal H}(A)\le n^{h-j}/(h-j)!$, we obtain
\begin{align*}
 g_e(\mathcal K)/D
 &\le \frac{2}{m}\sum_{j\in[h-1]}
 \frac{n^{j+1-h}}{\binom hj}\sum_{A\in\binom ej}d_{\mathcal H}(A)\\
 &\le \frac{2n}{m}\sum_{k\in[h-1]}\frac1{k!}<\frac{4n}{m}.
\end{align*}
The strict gap is a fixed positive multiple of $n$. Since
$g_e(M)=n\sum_{i\in[q]}\sum_{j\in[h-1]}n^{j-h}c_{\mathcal P_i,j}(e)$,
the matching estimate with error $o(n)$ gives the desired bound
$4/m$ after division by $n$. All estimates are uniform.
\end{proof}

\begin{proof}[Proof of Theorem~\ref{wrthIThmPacking}]
Take $\xi_h=\theta/(100h)$. It suffices to prove the result for
$0<\varepsilon<1$. Let $\mathcal G$ be regular of degree $r$ with
$\Delta_{h-1}(\overline{\mathcal G})\le \xi_h n$. By \eqref{wrthIEqShadowBounds},
\[
 \frac{\binom{n-1}{h-2}(n-h+1-\xi_h n)}{h-1}
 \le r\le\binom{n-1}{h-1},
\]
so $r=\Theta_h(n^{h-1})$. Choose $0<p<\min(\varepsilon/16,1/8)$,
and $0<\lambda<\theta p^{2h}/(32h)$. Let $K,\kappa$ be the constants of
Lemma~\ref{wrthILemRandomCompletion}. Let $K'=2^{h-1}K$ and choose
$0<\delta<\min(1/4,\varepsilon/8,\lambda/(64K'))$.
Choose an integer $m>2h$ sufficiently large and then
$0<\tau<1/20$ sufficiently small that
\begin{gather*}
  2/(m\delta)<\kappa,\qquad (h-1)/m<\varepsilon/8,\\
  K'\delta^{1-h}(5h\tau+4/m)<\lambda/64,
  \qquad 6\tau<\min(\varepsilon/8,\theta p^{2h}\delta/32).
\end{gather*}
These choices are possible by first making $m$ large enough for all
terms involving $1/m$, then making $\tau$ small enough for the remaining
terms. All parameters are now fixed before taking $n$ large. In particular,
$\xi_h$ was chosen before $\varepsilon,p,\lambda,\delta,m,\tau$ and is
independent of all of them.

Sample each edge of $\mathcal G$ independently with probability $p$ to form
$\mathcal R_1$, and let $\mathcal H=\mathcal G\setminus \mathcal R_1$ and $q=\lfloor(1-p-\tau)r/h\rfloor$.
By Lemma~\ref{wrthILemCommonSampling}, with probability $1-o(1)$ $\mathcal R_1$ satisfies
\eqref{wrthIEqCommon} on $V$ with relative error at most $\theta/4$ and $\Delta_{h-1}(\mathcal R_1)\le2pn$.
Chernoff bounds also give $hq\le d_{\mathcal H}(v)\le(1+5\tau)hq$ for all vertices,
since $d_{\mathcal H}(v)=(1-p)r\pm\tau r/4$ with probability $1-o(1)$. Indeed,
$hq\le(1-p-\tau)r$, and
$hq\ge(1-p-\tau)r-h$. The upper estimate follows for large $n$ since
\[
 (1+5\tau)(1-p-\tau)-(1-p+\tau/4)
 =\tau(15/4-5p-5\tau)>2\tau .
\]
Fix such a choice. The integer $q$ is positive for large $n$. The minimum codegree of $\mathcal H$ is at least
$n-h+1-\xi_h n-2pn\ge n/2$ for sufficiently large $n$.

Apply Lemma~\ref{wrthILemInitialPathSelection} to $\mathcal H,\mathcal R_1$ with
$p,\delta,\tau,m,q$ as above to obtain the sets $U_i$ and collections
$\mathcal P_i$.

Complete the collections successively, writing $\mathcal R_i$ for the
unused part of $\mathcal R_1$ at step $i$. For every $(h-1)$-set $S$ and
$j\in[q]$, count the used edges $S\cup\{v\}$ with $v\in U_j\setminus S$.
A bound on the maximum codegree of the used edges alone need not give
a sufficiently small bound on the number of neighbors removed from each $U_j$. As long as these counts are at most $T=\lambda\delta n/2$,
\eqref{wrthIEqCommonChange}, applied with the same vertex set $U_i$ before
 and after deleting used edges and with $D\le T$, bounds the error by
$\theta p^t|U_i|/2+2hT\le\theta p^t|U_i|$, since
$2hT=h\lambda\delta n<\theta p^{2h}\delta n/32$ and $|U_i|\ge\delta n/2$.
Thus \eqref{wrthIEqCommon} holds on $U_i$, and the number of paths is at most
$n/m\le\kappa|U_i|$.
Lemma~\ref{wrthILemRandomCompletion} applies for every such sequence of
previous choices.

For each $e\in \mathcal R_1$, the probability that this completion uses $e$ is
bounded, conditional on any sequence of previous completions with all counts at most $T$, by
\[
 b_i(e)=K'\delta^{1-h}\bigl(n^{1-h}1_{\{e\subseteq U_i\}}+
          \sum_{j\in[h-1]}n^{j-h}c_{\mathcal P_i,j}(e)\bigr).
\]
This follows from $|U_i|\ge\delta n/2$ in \eqref{wrthIEqCompletionBound}.
These probability bounds are fixed before completing any paths. Since
$q\le n^{h-1}$, Lemma~\ref{wrthILemInitialPathSelection} gives, uniformly in $e$,
\[
 \sum_{i\in[q]}b_i(e)\le K'\delta^{1-h}(\delta^h+5h\tau+4/m+o(1))
 <\lambda/16.
\]
Apply Lemma~\ref{wrthILemSuccessiveCounts} with $\mu=\lambda/16$ and the sets of edges
$A_{S,j}=\{S\cup\{v\}\in \mathcal R_1:v\in U_j\setminus S\}$. Each has size at most $|U_j|\le2\delta n$, and there are at most
$q\binom n{h-1}$ such sets. The new edges in each completion have maximum codegree at most two. Since $T-\mu\max_{S,j}|A_{S,j}|\ge3\lambda\delta n/8$,
we may take $\eta=3\lambda\delta/8$ in Lemma~\ref{wrthILemSuccessiveCounts} to obtain all the completions with
these counts at most $T$. Their cycles are edge-disjoint: the paths are
edge-disjoint in $\mathcal H$, and their new edges are distinct in
$\mathcal R_1$, disjoint from $\mathcal H$.

The leave $\mathcal L$ consists of the unused edges of $\mathcal R_1$ and
the edges of $\mathcal H$ not covered by the paths. Hence
its maximum codegree is at most
\[
 (2p+\delta+5\tau+(h-1)/m+o(1))n<\varepsilon n.
\]
This proves Theorem~\ref{wrthIThmPacking}.
\end{proof}

We have now proved Lemma~\ref{wrthILemExtension} and Theorem~\ref{wrthIThmPacking}.
It remains to prove Lemma~\ref{wrthILemDeletion}, for which we need to change
the edges of prescribed paths without changing their ends.

\section{Changing the orders of paths}\label{wrthISecExchanges}
To prove Lemma~\ref{wrthILemDeletion}, we must choose the edges joining
prescribed paths before the regular subhypergraph to be deleted is known.
In this section we construct collections of paths with several possible
orders of their vertices. All the orders of each path agree in their
first and last $h-1$ positions. In a cyclic order containing these paths
on disjoint intervals, a position other than the first or last $h-1$
positions of a path has at least $h-1$ positions of that path on either
side. Every interval of $h$ positions containing it is therefore contained
in the path. Thus an interval giving an additional edge uses only positions
outside the paths or among their fixed first or last $h-1$ positions.
Changing the orders leaves all additional edges unchanged. We first
construct paths on symbols and later assign vertices of $V$ to these symbols.

In each construction, choose new symbols distinct from one another and from all
symbols used previously. These symbols may occur in the hypergraphs to which we apply a later
construction. The vertices of $V$ are the \emph{original vertices}; all other
symbols are auxiliary. Distinct auxiliary symbols need not be assigned distinct
vertices unless injectivity is required.

Let $\Omega$ be the set of all symbols under consideration, including
auxiliary symbols when present. For $x\in\Omega$, let $\mathbf e_x$ be the vector in
$\mathbb Z^{\Omega}$ with coordinate one at $x$ and zero elsewhere.
For a hypergraph $\mathcal A$ on $\Omega$, its degree vector is
$\mathbf d(\mathcal A)=(d_{\mathcal A}(x))_{x\in\Omega}$.
When comparing hypergraphs we take their degree vectors on the same set
of symbols, with zero coordinates for absent symbols.
We shall construct an indexed collection of sets of symbols, each of size
at least $h$. Different indices may give the same set; we count such sets with multiplicity. For each member of the indexed collection we specify a nonempty family of orders, all
agreeing in their first and last $h-1$ positions. Each order determines a tight path on that set. Call an $h$-set a \emph{possible edge} if it is an edge of the path determined by at least one specified order of at least one set.
The possible edges form a set, even when the sets repeat. When we choose
one order for each indexed member, we count the edges of the paths with
multiplicity, including repetitions between paths. If a vertex-disjoint subcollection of these paths is placed on disjoint intervals in a cyclic order, changing to other specified orders leaves the additional edges unchanged, by the observation at the start of this section.

We first consider what happens when two adjacent symbols are exchanged.
Let $S,T$ be disjoint $(h-1)$-sets and let $x,y$ be distinct symbols outside $S\cup T$.
Choose orders of $S,T$. On the set $S\cup T\cup\{x,y\}$ of size $2h$,
consider the two orders $(S,x,y,T)$ and $(S,y,x,T)$. The exchanged
positions $h,h+1$ lie outside the first and last $h-1$ positions.
The edge sets of the two paths are
\begin{equation}\label{wrthIEqBasicExchange}
 \mathcal K\sqcup\{S\cup\{x\},T\cup\{y\}\},\qquad \mathcal K\sqcup\{S\cup\{y\},T\cup\{x\}\},
\end{equation}
where the $h-1$ edges in $\mathcal K$ contain both $x$ and $y$ and
are unchanged by the interchange.

To control the number of sets containing specified original vertices when
we assign vertices to the auxiliary symbols, we impose a further condition: the symbols in each set that belong to the vertex sets of the two hypergraphs, if any, must lie in a single edge of one of those hypergraphs.

\begin{lemma}\label{wrthILemTwoOrders}
Let $h\ge3$, and let $\mathcal E,\mathcal E'$ be edge-disjoint simple $h$-uniform hypergraphs
with equal degree vectors and at most $M$ edges each. There is an indexed
collection of sets of size $2h$, each with two specified orders agreeing
in their first and last $h-1$ positions, and an $h$-uniform hypergraph $\mathcal K$.
Choosing the first order of every set gives the edges $\mathcal K\sqcup \mathcal E$,
with each edge occurring exactly once. Choosing the second gives $\mathcal K\sqcup \mathcal E'$, also without repetitions. Every
edge of $\mathcal K$ contains a new symbol. The numbers of sets and new symbols
are bounded in terms of $h,M$. The vertices of $\mathcal E$ or $\mathcal E'$ in each set, if any, are
contained in a single edge of $\mathcal E\cup \mathcal E'$.
\end{lemma}

\begin{proof}
The two hypergraphs have the same number $m$ of edges, since their degree
sums agree. If $m=0$, take the empty collection and $\mathcal K=\varnothing$.
Otherwise pair their edges arbitrarily. For each pair $X\in\mathcal E$,
$Y\in\mathcal E'$, write
\[
 X\setminus Y=\{x_1,\ldots,x_k\},\qquad
 Y\setminus X=\{y_1,\ldots,y_k\},\qquad k=h-|X\cap Y|.
\]
Here $k\ge1$ by edge-disjointness. Take $k$ distinct new symbols
$p_1,\ldots,p_k$ for this pair. Index all triples from all pairs by $a$,
writing them as $(x_a,p_a,y_a)$.

The directed multigraph on $V(\mathcal E)\cup V(\mathcal E')$ with arcs
$x_a\to y_a$ has no loops. Its indegree and outdegree at each vertex
agree, since removing the common vertices of each pair subtracts the
same degree vector from both hypergraphs. Partition its arcs into
directed cycles with distinct vertices: starting with any arc, follow
outgoing arcs until a vertex first repeats. Each vertex reached has
positive indegree and hence positive outdegree. The segment between
the two visits to the repeated vertex is a directed cycle. Deleting
its arcs preserves the equality of indegrees and outdegrees, so we
can repeat until no arc remains. For each cycle $C$, take a separate
$(h-1)$-set $U_C$ of new symbols.

Starting from $X$, leave $X\cap Y$ unchanged, replace the $x_i$ by the
$p_i$ in order, and then replace the $p_i$ by the $y_i$ in the same
order, obtaining $Y$. For a replacement $v\to w$ at a triple indexed
by $a$, let $S$ be the other $h-1$ symbols of the current edge and let
$C$ be the cycle containing the arc $x_a\to y_a$. Choose orders of $S$
and $U_C$ and apply \eqref{wrthIEqBasicExchange} with $x=v$, $y=w$ and
$T=U_C$. The two orders give the following changed edges:
\[
 \{S\cup\{v\},U_C\cup\{w\}\}
 \longrightarrow
 \{S\cup\{w\},U_C\cup\{v\}\}.
\]
The symbol $w$ is outside the current edge and $U_C$ is disjoint from
all the input vertices and all the $p_a$, so the set has size $2h$.
The vertices of the two hypergraphs in this set belong to $X$ in the
first stage and to $Y$ in the second.

Consider the lists of changed edges in the first and second orders.
Each intermediate edge occurs in both lists, after one replacement
and before the next. Its new symbols identify its pair and form a
nonempty initial segment of $p_1,\ldots,p_k$ in the first stage or a
nonempty final segment in the second. Within either stage the lengths
of the segments are distinct. A nonempty proper initial segment
contains $p_1$, whereas a nonempty proper final segment does not.
The full set of $p_i$ occurs only at the junction of the two stages.
Thus all intermediate edges are distinct, and none is an initial or
final edge. The initial and final edges are distinct by simplicity and
edge-disjointness. In each list the changed edges containing $U_C$
consist of $U_C$ together with each $p_a$ on $C$ and each vertex of $C$,
exactly once: the tails and heads of the arcs of $C$ each list its
vertices once. These edges cannot coincide with any intermediate,
initial or final edge, or with edges for other cycles. Thus neither
list has repeated edges, and their set differences are $\mathcal E$
and $\mathcal E'$, respectively.

The pair $\{x_a,p_a\}$ occurs together only in the set for the
replacement $x_a\to p_a$: $p_a$ occurs only in the exchanges for its
pair of input edges, is inserted when $x_a$ is removed, and $x_a$ is
absent from $Y$. Similarly, $\{p_a,y_a\}$ occurs together only in the
set for $p_a\to y_a$, since $y_a$ is absent from $X$ and enters the
current edge when $p_a$ is removed. Every unchanged edge contains its
exchanged pair, so it occurs in no other set. Within its own set it
cannot coincide with a changed edge, which contains only one of the
exchanged symbols, and the edges within either order are distinct.
Adding the unchanged edges to both lists therefore gives
$\mathcal K\sqcup\mathcal E$ and $\mathcal K\sqcup\mathcal E'$ without
repetitions. All common edges contain a new symbol. There are at most
$hm$ triples, two sets per triple, and at most $hm/2$ cycles since each
cycle has at least two arcs. Hence there are at most $2hm$ sets and
$hm+(h-1)hm/2$ new symbols, as required.
\end{proof}

\begin{lemma}\label{wrthILemLocalRealization}
Fix $h\ge3$ and integers $m\ge1$, $M\ge0$. Let $\mathcal E_1,\ldots,\mathcal E_m$ be simple
$h$-uniform hypergraphs with identical degree vectors and at most
$M$ edges each. There exist an $h$-uniform hypergraph $\mathcal K$, every edge
of which contains a new symbol, and an indexed collection of sets of size at least
$h$, each with a nonempty family of orders agreeing in their first and
last $h-1$ positions. For each $j\in[m]$ one can choose one order for each indexed member
so that the edges of the paths partition $\mathcal K\sqcup \mathcal E_j$. The vertices of $\bigcup_{j\in[m]}\mathcal E_j$ in each
set, if any, are contained in a single edge of that union.
The number and sizes of the sets and the number of new symbols are
bounded in terms of $h,m,M$.
\end{lemma}
\begin{proof}
We first choose orders whose paths have edge set $\mathcal E_j$ together
with an additional family $\mathcal A_j$ depending on $j$. We make the $\mathcal A_j$
pairwise disjoint. We shall then apply the preceding lemma to
consecutive pairs to include the edges of every $\mathcal A_i$ except $\mathcal A_j$. When $m=1$ no such pair is needed.

Write $\mathcal E=\bigcup_{j\in[m]} \mathcal E_j$. If $\mathcal E$ is empty,
take $\mathcal K$ and the indexed collection to be empty.
For each $E\in\mathcal E$, choose $x\in E$ and fix an order of
$E\setminus\{x\}$ as the first $h-1$ positions and an order of an
$(h-1)$-set of new symbols as the last $h-1$ positions. Let
$L=3m+2h+2$, and take $hL$ further new symbols indexed by
$[h]\times\mathbb Z_L$, where $\mathbb Z_L$ denotes the integers modulo $L$.
In order $j\in[m]$, arrange these symbols in consecutive blocks
\[
 (1,i+j),(2,i+3j),(3,i+j),\ldots,(h,i+j)
 \qquad(i=0,\ldots,L-1),
\]
with second coordinates taken modulo $L$. Insert $x$ before the first
block if $E\in\mathcal E_j$, and immediately after the first symbol of
that block otherwise. Each of the $hL$ symbols occurs exactly once,
since for each first coordinate its second coordinates run through
all residues. The only edge with no new symbol is $E$, and it occurs
precisely when $E\in\mathcal E_j$.

We verify that no other edge occurs in two orders. An edge consisting
entirely of the $hL$ symbols contains one symbol with each first
coordinate. The second coordinate at $2$ minus that at $1$ is $2j$
if the two symbols belong to the same block, and $2j-1$ otherwise.
These values, taken modulo $L$, determine $j$, since the pairs
$\{2j-1,2j\}$ for $j\in[m]$ are disjoint and lie in $[2m]$.
An edge other than $E$ itself that contains a vertex of $E$ contains at
least one of the $hL$ symbols, all of which lie in the first block:
even when $x$ is inserted after its first symbol, at most $h-1$
symbols can follow $x$ in the edge. For different $j$ the first blocks
are disjoint, since at each first coordinate the second coordinates
are distinct (in particular $3m<L$). Similarly, an edge meeting the
fixed last $h-1$ positions contains at least one of the $hL$ symbols,
all in the last block; these last blocks are disjoint across orders
by the same argument. No edge meets both $E$ and the last $h-1$
positions, as the intervening sequence is longer than $h$.
Edges of different types cannot coincide: the first type meets neither
fixed set, the second meets $E$ but not the fixed last positions, and
the third meets the fixed last positions but not $E$. Use distinct new symbols for
different $E\in\mathcal E$.

Let $\mathcal A_j$ be the family of edges of the paths obtained by choosing the
$j$th order of every set constructed for $E\in \mathcal E$, excluding the
edges equal to $E$ itself. The families $\mathcal A_j$ are simple and pairwise
disjoint, and each of their edges contains a new symbol. The degree
vector of the edges of the paths on each set is independent of the
chosen order. Indeed, the first and last $h-1$ symbols are fixed, and every other position belongs to
exactly $h$ edges of the path. For each of the first and last $h-1$ positions, the number of edges containing its symbol depends only on its distance from the nearer end of the path. Thus $\mathbf d(\mathcal A_j)+\mathbf d(\mathcal E_j)$ is
independent of $j$, so the degree vectors of the $\mathcal A_j$ are equal.
Apply Lemma~\ref{wrthILemTwoOrders}, with separate new symbols, to each pair
$\mathcal A_i,\mathcal A_{i+1}$ for $i\in[m-1]$, and let $\mathcal K_i$ be the hypergraph common to the two choices of orders.
For $\mathcal E_j$, choose order $j$ on every set constructed for $\mathcal E$.
In the application of Lemma~\ref{wrthILemTwoOrders} to $\mathcal A_i,\mathcal A_{i+1}$, choose
the first orders if $i<j$ and the second orders otherwise. The choices for $i<j$ include the edges of $\mathcal A_1,\ldots,\mathcal A_{j-1}$,
and those for $i\ge j$ include the edges of $\mathcal A_{j+1},\ldots,\mathcal A_m$,
each once, along with all edges of the corresponding $\mathcal K_i$. Therefore the edges of the chosen paths partition $\mathcal K\sqcup \mathcal E_j$, where
\[
 \mathcal K=\bigsqcup_{k\in[m]} \mathcal A_k\ \sqcup\ \bigsqcup_{i\in[m-1]}\mathcal K_i.
\]
Every edge of $\mathcal K$ contains a new symbol and all the unions are disjoint
by construction. A set obtained from Lemma~\ref{wrthILemTwoOrders} for
$\mathcal A_i,\mathcal A_{i+1}$ contains vertices of $\mathcal A_i\cup\mathcal A_{i+1}$ only from a single edge of that union. Any vertices of $\mathcal E$ in that edge lie in the edge $E$ for which the specified order was constructed. The sets
constructed directly for $\mathcal E$ also have the required property. Since $|\mathcal E|\le mM$ and
$L$ depends only on $h,m$, all bounds follow from Lemma~\ref{wrthILemTwoOrders}.
\end{proof}

The preceding lemma lets us obtain any one of a bounded number of
hypergraphs with the same degree vector by changing the orders of
paths, without changing the edges joining them.

\section{Selecting hypergraphs with prescribed degree vectors}\label{wrthISecRouting}

Before the deletion is specified, we must construct families of
hypergraphs with a common degree vector within each family, as required
by Lemma~\ref{wrthILemLocalRealization}. Once the deletion is specified,
we choose one member of each family so that their edge sets partition
the remaining original edges together with a fixed set of additional edges.
Throughout this section, bounded means bounded in terms of $h$ alone.

Use the degree and coordinate vectors of Section~\ref{wrthISecExchanges}.
For an original edge $E$ and a vertex $z\in E$, we have
\begin{equation}\label{wrthIEqAssigned}
 \mathbf d(\{E\})=h\mathbf e_z+\sum_{x\in E\setminus\{z\}}(\mathbf e_x-\mathbf e_z).
\end{equation}
We use the vectors $\mathbf v_t=h\mathbf e_z$ for indices $t=z$ and
$\mathbf v_t=\mathbf e_x-\mathbf e_z$ for indices $t=(x,z)$ with $x\ne z$.
To describe the families, consider lists of bounded length, each entry
having an index $t$, a sign $\sigma\in\{-1,1\}$ and a label $\lambda\in\{0,1\}$.
Count repeated entries separately. For each list prescribe allowed
choices of its labels and, if applicable, whether to include a fixed
original edge $E$. Require the vector
$\mathbf d(\{E\})+\sum\sigma\lambda\mathbf v_t$ to be constant over the
allowed choices, where the first term is zero if $E$ is not included
and the sum is over the entries of the list. We will construct a family
for each list; to choose compatible members from all families, we seek
assignments satisfying
\begin{equation}\label{wrthIEqSignedCount}
 \sum_{\text{entries of index }t}\sigma\lambda=0\qquad\text{for every }t.
\end{equation}

For each $t$ choose disjoint edge sets $\mathcal A,\mathcal B$ with
$\mathbf d(\mathcal A)-\mathbf d(\mathcal B)=\mathbf v_t$. For $t=(x,z)$,
take $\mathcal A=\{U\cup\{x\}\}$ and $\mathcal B=\{U\cup\{z\}\}$,
where $U$ is a new $(h-1)$-set. For $t=z$, use distinct new symbols
$u_{ij}$ ($i\in[h],j\in[h-1]$) and take
\[
 \mathcal A=\{\{z,u_{i1},\ldots,u_{i,h-1}\}:i\in[h]\},\qquad
 \mathcal B=\{\{u_{1j},\ldots,u_{hj}\}:j\in[h-1]\}.
\]
Every $u_{ij}$ has degree one on each side, and $z$ has degrees $h,0$.
For a directed multigraph $J$, write $\delta_J^+(z)$ and
$\delta_J^-(z)$ for the sets of arcs leaving and entering $z$ and
$f(A)=\sum_{e\in A}f(e)$ for a function $f$ on its arcs. The net outflow
at $z$ is $f(\delta_J^+(z))-f(\delta_J^-(z))$; a circulation has zero
net outflow everywhere. Parallel arcs are counted separately. We use
the integral max-flow min-cut theorem~\cite[Theorems~7.1 and~7.2]{vanLintWilson}.

\begin{lemma}\label{wrthILemNetwork}
For any integer $m\ge1$ there is a loopless directed multigraph $J$ on $m$
vertices, with equal indegree and outdegree at each vertex, both at most ten, with at least
$\min(|S|,m-|S|)$ arcs leaving each set $S$. Consequently, if $c$ is a positive integer and $(b_v)$ are integers
of sum zero with $|b_v|\le c$, there is an integral flow with values
in $[0,c]$ and net outflow $b_v$ at each vertex $v$.
\end{lemma}
\begin{proof}
Choose ten independent uniform permutations of the vertices and take an arc from each vertex to its image in each permutation.
For a set $S$ of size $1\le s\le m/2$, write $p=s/m$. If fewer than $s$ arcs leave
$S$, at least $9s$ of the $10s$ arcs with tails in $S$ have heads in $S$. For any
fixed choice of $9s$ pairs consisting of a vertex of $S$ and a permutation index, sampling without replacement in each
permutation gives a probability of at most $p$ for each successive
image to lie in the set, conditional on the preceding images all lying
in it. Independence of the ten permutations gives the bound $p^{9s}$. The union bound over sets of
size $s$ is at most
$\binom ms\binom{10s}s p^{9s}\le(10\mathrm e^2p^8)^s$.
Summing over $s\ge1$ gives a probability less than one, since
$p\le1/2$ and $10\mathrm e^2/256<1/3$. Thus the permutations can be chosen so that at least $s$ arcs leave every such set.
Equal indegree and outdegree at every vertex imply that equally many arcs enter and leave each set. Applying the bound to its complement gives the bound for larger sets. Delete loops if present.
Give each arc capacity $c$, join a source to vertices with $b_v>0$
with capacity $b_v$, and join vertices with $b_v<0$ to a sink with
capacity $-b_v$. Let $B=\sum_{b_v>0}b_v$. The cut corresponding to a
set $S$ of vertices of $J$ on the source side has capacity at least
$B-\sum_{v\in S}b_v+c\min(|S|,m-|S|)\ge B$, since the zero sum and
$|b_v|\le c$ imply $\sum_{v\in S}b_v\le c\min(|S|,m-|S|)$. The integral max-flow
min-cut theorem supplies a flow of value $B$, saturating all source
and sink arcs. Its restriction has net outflow $b_v$.
\end{proof}

For each index $t$, take $J_t$ as in Lemma~\ref{wrthILemNetwork} on
the $k_t>0$ entries of index $t$. Give each arc $e$ its own pair
$\mathcal A_e,\mathcal B_e$ with degree-vector difference $\mathbf v_t$, using the construction above and distinct auxiliary symbols
for distinct arcs. Their union over all arcs is denoted by $\mathcal Q_0$.
Assign $\mathcal A_e$ to the head and $\mathcal B_e$ to the tail if the
arc label $\mu(e)=0$, and interchange them if $\mu(e)=1$.

For each list, form a family of hypergraphs by taking every allowed
assignment of entry labels and every choice of binary labels on its
incident arcs. Within a list an arc has one label even if both endpoints
belong to the list; different lists may choose labels independently.
Require that at
each entry $w$ of index $t$ and sign $\sigma$,
\begin{equation}\label{wrthIEqEntryBalance}
 \mu(\delta_{J_t}^+(w))-\mu(\delta_{J_t}^-(w))=\sigma\lambda.
\end{equation}
Each member consists of the edge sets assigned to its entries and the
original edge if included. These edges are distinct: different arcs use
disjoint auxiliary symbols and the two endpoints of one arc receive
disjoint edge sets. Changing $\mu(e)$ from $0$ to $1$ adds $\mathbf v_t$
at the tail and subtracts it at the head. Relative to all arc labels
being zero and no original edge included, the degree-vector change is
therefore $\mathbf d(\{E\})+\sum\sigma\lambda\mathbf v_t$, with the
first term zero if $E$ is absent. By hypothesis all members have the same
degree vector, including at auxiliary symbols. Each $J_t$ has at most
$10k_t$ arcs and total degree at most twenty at each entry; hence each
list gives a bounded number of members with bounded numbers of edges.

If the chosen entry labels satisfy~\eqref{wrthIEqSignedCount}, then on
$J_t$ the prescribed net outflows $\sigma\lambda$ sum to zero.
Lemma~\ref{wrthILemNetwork} with $c=1$ gives binary arc labels satisfying
\eqref{wrthIEqEntryBalance} simultaneously. The resulting members
partition $\mathcal Q_0$ together with the included original edges,
since each arc contributes its two edge sets once and the original
edges occur in distinct lists in our application.

\begin{lemma}\label{wrthILemRouting}
Fix $0<\alpha\le1$. Let $\mathcal X_0$ be a simple $h$-uniform hypergraph on $V$, where $|V|=n$, with
$\Delta_{h-1}(\mathcal X_0)\le\alpha n$, and let $\mathcal T$ be a spanning subhypergraph of $\mathcal X_0$.
For sufficiently large $n$ in terms of $h,\alpha$, there exist indexed families of simple
$h$-uniform hypergraphs on symbols and a fixed simple hypergraph $\mathcal Q_0$, each of whose edges contains an auxiliary symbol, with the following properties.
\begin{enumerate}[label=(\roman*)]
\item Each family is nonempty and has $O_h(1)$ members, each with $O_h(1)$ edges, and all
members of the family have the same degree vector. For every spanning $\mathcal D_0\subseteq \mathcal X_0$ with $\mathbf d(\mathcal D_0)=\mathbf d(\mathcal T)$, one can select
one member from each family so that the selected edge sets partition
$\mathcal Q_0\sqcup(\mathcal X_0\setminus \mathcal D_0)$.
\item There are $O_h(\alpha n^h)$ families, auxiliary symbols and edges counted with multiplicity (once for each indexed member in which the edge appears). Each auxiliary symbol is contained in $O_h(1)$ such edges,
and each original vertex in $O_h(\alpha n^{h-1})$.
\item Every edge of $\mathcal X_0$ occurs, and the only edges in the families with
two or more original vertices are edges of $\mathcal X_0$, each occurring
in only one family and in $O_h(1)$ of its members. Every other edge contains at most one original vertex and at least one auxiliary symbol.
\end{enumerate}
\end{lemma}
\begin{proof}
\noindent\emph{Constructing the indexed families.}
Let $c=\max\{1,\Delta_2(\mathcal X_0)\}$ and choose $J$ on $V$ by
Lemma~\ref{wrthILemNetwork}. Using~\eqref{wrthIEqAssigned}, specify the following lists and allowed assignments.
\begin{enumerate}[label=(\alph*),leftmargin=*]
\item For each $E\in\mathcal X_0$, take, for each $z\in E$, a group of
$h$ entries of indices $z$ and $(x,z)$ for $x\in E\setminus\{z\}$, all
with sign $+1$. Either retain $E$ and label all entries $0$, or omit $E$
and label the entries of exactly one group $1$ and the others $0$.
\item For each $E\in\mathcal T$, take the same list with all signs $-1$.
Label the entries of exactly one group $1$ and the others $0$, without
including $E$.
\item For each $x\in V$ and arc $e=u\to v$ of $J$, take $c$ lists with
three entries of indices $(x,u),(x,v),(v,u)$ and signs $+1,-1,-1$,
and as many with the opposite signs. If $x=u$ or $x=v$, omit the
entry with equal coordinates. Allow all labels $0$ or all labels $1$,
and include no original edge. The signed vectors sum to zero since
$\mathbf e_x-\mathbf e_u=(\mathbf e_x-\mathbf e_v)+(\mathbf e_v-\mathbf e_u)$.
\end{enumerate}
The identities ensure the required constant degree-vector expression.
Apply the construction above to fix the families and $\mathcal Q_0$.

\medskip
\noindent\emph{Choices for a given deletion.}
Given $\mathcal D_0$ with $\mathbf d(\mathcal D_0)=\mathbf d(\mathcal T)$,
join intersecting edges in the bipartite graph on separate copies of
$\mathcal T$ and $\mathcal D_0$. For $\mathcal S\subseteq\mathcal T$ let
$U=\bigcup_{E\in\mathcal S}E$ and $N(\mathcal S)$ be its neighborhood. Then
\[
 h|\mathcal S|\le\sum_{z\in U}d_{\mathcal T}(z)
 =\sum_{z\in U}d_{\mathcal D_0}(z)\le h|N(\mathcal S)|.
\]
Since $|\mathcal T|=|\mathcal D_0|$, Hall's theorem gives a perfect
matching. Assign both edges of each matched pair to a vertex in their
intersection. Equally many edges of each hypergraph are assigned to each $z$.

In (a) retain precisely $\mathcal X_0\setminus\mathcal D_0$; for the
other edges in (a) and all edges in (b), label the group of the assigned
vertex $1$ and the others $0$. The signed count for each single vertex
is zero. For $x\ne z$, let $a_x(z)$ count the edges of $\mathcal T$
containing $x$ assigned to $z$ minus the corresponding count in
$\mathcal D_0$, and put $a_x(x)=0$. The signed count for $(x,z)$ is
$-a_x(z)$. We have
\[
 |a_x(z)|\le c,\qquad \sum_z a_x(z)=\sum_x a_x(z)=0.
\]
For distinct $x,z$, both counts defining $a_x(z)$ are between zero and $d_{\mathcal X_0}(\{x,z\})\le c$, proving the bound. For fixed $x$, the sum over $z$ is the difference of the degrees at $x$ minus the difference of the numbers of edges assigned to $x$. Both differences are zero. For fixed $z$, the sum over $x$ is $h-1$ times the difference of the numbers of edges assigned to $z$, since each edge assigned to $z$ contains $h-1$ other vertices. This difference is also zero.

By Lemma~\ref{wrthILemNetwork}, take integral flows $g_x$ on $J$ with
values in $[0,c]$ and net outflows $a_x$. Since $\sum_x a_x(z)=0$ for
every $z$, their sum $g=\sum_{x\in V}g_x$ is an integral circulation
with values in $[0,nc]$.
By the corollary to Theorem~7.4 of~\cite[p.~67]{vanLintWilson},
$g$ is the sum of $n$ integral circulations $H_x$ ($x\in V$) satisfying
\[
 0\le\left\lfloor\frac{g(e)}n\right\rfloor
 \le H_x(e)\le\left\lceil\frac{g(e)}n\right\rceil\le c
 \qquad(e\in E(J)).
\]
To apply the corollary to a digraph without parallel arcs, subdivide
each arc of $J$ once, assigning its value under $g$ to both resulting arcs.
Conservation at each new vertex ensures that the two arcs have equal
values in each circulation of the decomposition, so it also holds on $J$.
Put $f_x=g_x-H_x$, which is integer-valued. Since $H_x$ is a circulation, both $g_x(e)$ and
$H_x(e)$ lie in $[0,c]$, and $\sum_{x\in V}H_x=g$, we have
\[
 f_x(\delta_J^+(z))-f_x(\delta_J^-(z))=a_x(z),\qquad
 |f_x(e)|\le c,\qquad\sum_{x\in V}f_x(e)=0.
\]
In (c), label all entries $1$ in $|f_x(e)|$ lists of signs $+1,-1,-1$
if $f_x(e)>0$, or of opposite signs if $f_x(e)<0$, and label the rest $0$.
For $x\ne z$, the first two entries, where present, contribute the net
outflow $a_x(z)$ at $(x,z)$, cancelling $-a_x(z)$. The third entries
for $e=u\to v$ contribute $-\sum_x f_x(e)=0$ at $(v,u)$, counting
coincident indices separately. Thus~\eqref{wrthIEqSignedCount} holds.
The construction gives one member of each family whose edge sets together
partition
$\mathcal Q_0\sqcup(\mathcal X_0\setminus\mathcal D_0)$. Taking
$\mathcal D_0=\mathcal T$ shows that the families are nonempty, proving (i).

\medskip
\noindent\emph{Bounds on the numbers of families, symbols and edges.}
The lists in (a) and (b) have $O_h(|\mathcal X_0|)$ entries in total,
and those in (c) have $O_h(n^2c)$ since $J$ has at most $10n$ arcs.
A fixed vertex $v$ appears in the indices of $O_h(\Delta(\mathcal X_0)+nc)$
entries: in (a) and (b) it must belong to the edge, and in (c) it must
be $x$ or an endpoint of the arc, with at most twenty arcs incident
with $v$. The number of arcs of each $J_t$ is at most ten times the number
of entries of index $t$. Each arc uses a bounded number of symbols and
edges, and its original vertices have nonzero coordinates in $\mathbf v_t$.
Each arc contributes edges to at most two families, each having a bounded number of members. Thus the numbers of families, auxiliary symbols and edges counted with multiplicity are all $O_h(|\mathcal X_0|+n^2c)=O_h(\alpha n^h)$, and the number of edges counted
with multiplicity containing $v$ is $O_h(\Delta(\mathcal X_0)+nc)=
O_h(\alpha n^{h-1})$ by \eqref{wrthIEqCoarseShadow}, since
$c=O_h(\alpha n^{h-2})$ for sufficiently large $n$.
Each auxiliary symbol is introduced for one arc and occurs only in the families at its endpoints. Only the original edges in (a) contain two
or more original vertices. Each occurs in its own family, since retaining
it and labelling all incident arcs $0$ satisfies the prescribed net outflow equations.
This proves (ii) and (iii).
\end{proof}

In the next section we apply Lemma~\ref{wrthILemLocalRealization} to obtain
orders of paths, assign vertices to the auxiliary symbols, and complete
the paths to Hamiltonian cycles.

\section{Hamiltonian decompositions after deletion}\label{wrthISecDeletion}
We finish the proof of Lemma~\ref{wrthILemDeletion}. First we assign a vertex
of $V$ to each auxiliary symbol in the construction of Section~\ref{wrthISecExchanges},
fixing the original vertices. The assignment must be injective on each
set on which we have specified orders, and distinct possible edges must
have distinct images. The assignment need not be injective on all symbols.
We also require that the images of possible edges avoid a given hypergraph
and that the multiset of image sets satisfies the degree bounds in
Corollary~\ref{wrthICorBoundedPathCompletion}, so that we can complete
the paths to Hamiltonian cycles.
We then prove the result for deletions with a prescribed degree vector,
before allowing the common degree of a regular deletion to vary.

\begin{lemma}\label{wrthILemEmbed}
Fix constants $C_0>0$ and positive integers $b,b_0$ with $b\ge h$.
Let $\mathcal C$ be a finite multiset of sets of symbols, each of size
at least $h$ and at most $b$. Let $\mathcal E$ be a set of $h$-sets,
each contained in some member of $\mathcal C$. The elements of a set $V$
of size $n$ are the original vertices, and all other symbols are auxiliary.
Suppose each auxiliary symbol belongs to at most $b_0$ members of $\mathcal C$
(counting multiplicity). As in Section~\ref{wrthISecSuccessive}, $d_{\mathcal C}(S)$ counts members containing $S$, with multiplicity. For a fixed $\alpha>0$, suppose
\[
 d_{\mathcal C}(S)\le C_0\alpha n^{h-|S|}
 \qquad(S\subseteq V,\ |S|<h).
\]
Let $\mathcal F$ be an $h$-uniform hypergraph on $V$ with
$\Delta_{h-1}(\mathcal F)\le\alpha n$ containing no edge of $\mathcal E$ contained in $V$.

For sufficiently small $\alpha>0$ in terms of $C_0,b,b_0,h$, and all
sufficiently large $n$ in terms of these constants and $\alpha$, there
is a map $\varphi$ from the symbols to $V$ that fixes each vertex of $V$ and is
injective on every member of $\mathcal C$. Distinct edges in $\mathcal E$ have distinct
images, all outside $\mathcal F$. In the multiset of images of members of $\mathcal C$,
every $j$-subset of $V$ has degree $O(\alpha n^{h-j})$ for $j\in[h-1]$.
The implicit constants depend only on $C_0,b,b_0,h$.
\end{lemma}
\begin{proof}
We fix the original vertices and assign a vertex to each auxiliary symbol in turn.
At each step we exclude vertices for three reasons.

\smallskip
\noindent\emph{Injectivity.}
For each auxiliary symbol $x$ let $W_x$ consist of $x$ and all symbols
in members of $\mathcal C$ containing $x$. We maintain injectivity on the
assigned symbols in each $W_x$. This implies injectivity on each member of
$\mathcal C$, since a member either contains an auxiliary symbol or is
fixed pointwise. Put $L=1+b_0(b-1)$. Each $W_x$ has size at most $L$,
and each auxiliary symbol $y$ belongs to at most $L$ such sets, since
$y\in W_x$ if and only if $x\in W_y$ for auxiliary $x,y$.
When assigning $y$, excluding the images of already assigned symbols in
these sets excludes at most $L(L-1)$ vertices.

\smallskip
\noindent\emph{Degree bounds.}
Let $\mathcal A$ be the multiset of sets of images of the already assigned
symbols in each member of $\mathcal C$, including empty sets. Fix
$K\ge\max\{1,C_0,8bb_0 2^{b-1}\}$ and maintain
\[
 d_{\mathcal A}(S)\le D_j:=K^{j+1}\alpha n^{h-j}
 \qquad(|S|=j<h).
\]
Initially these inequalities hold by hypothesis, with
$d_{\mathcal A}(\varnothing)=|\mathcal C|$. Only members containing
the current symbol change. For each such member and each subset $U$ of
its already assigned images with $|U|=j-1$, $j\in[h-1]$, exclude $v\notin U$
if $d_{\mathcal A}(U\cup\{v\})\ge D_j/2$. Since
\[
 \sum_{v\notin U}d_{\mathcal A}(U\cup\{v\})\le b\,d_{\mathcal A}(U),
\]
at most $2bD_{j-1}/D_j=2bn/K$ vertices are excluded for each $U$.
There are at most $b_0 2^{b-1}$ choices of $U$, counting multiplicity,
so at most $n/4$ vertices are excluded in all. Every nonempty set of size
less than $h$ whose degree increases has the form $U\cup\{v\}$ for one
of these choices.
Its degree before the assignment is less than $D_j/2$ and increases by
at most $b_0$. For $n\ge K$ sufficiently large that
$b_0\le K^h\alpha n/2$, we have $b_0\le D_j/2$ for every $j<h$.
Thus the degree bounds are preserved, including the unchanged degree of
the empty set.

\smallskip
\noindent\emph{Forbidden and repeated edges.}
Let $\mathcal F'$ consist of $\mathcal F$ and the images of all edges of
$\mathcal E$ whose symbols have already been assigned. Since every such
edge image lies in a member of $\mathcal A$, each member containing an
$(h-1)$-set $S$ contributes at most $b-h+1$ edges containing $S$. Thus
\[
 d_{\mathcal F'}(S)\le d_{\mathcal F}(S)+(b-h+1)d_{\mathcal A}(S)
 \le \bigl(1+(b-h+1)K^h\bigr)\alpha n.
\]
Put $d=b_0\binom{b-1}{h-1}$. At most $d$ edges of $\mathcal E$ contain
the current symbol $x$. For each edge completed when $x$ is assigned,
its other symbols have distinct images forming an $(h-1)$-set $S$.
Exclude $v\notin S$ if $S\cup\{v\}\in\mathcal F'$. This excludes at most
$d(1+(b-h+1)K^h)\alpha n$ vertices in all, ensuring that the new images
avoid $\mathcal F$ and all earlier edge images. Distinct edges completed at the
same step both lie in $W_x$, so their images are distinct by the first
requirement. The edges entirely in $V$ already have distinct images and
avoid $\mathcal F$ by hypothesis.

Choose $\alpha$ small enough that $d(1+(b-h+1)K^h)\alpha\le1/8$, and
$n$ large enough that $L(L-1)\le n/8$, in addition to the preceding
requirements. At most $n/8+n/4+n/8=n/2$ vertices are excluded at each
step, so the assignment can always be continued. This proves the lemma.
\end{proof}

We can now combine the preceding constructions to allow deletions with a prescribed degree vector.

\begin{lemma}\label{wrthILemFixedDegree}
There exist $c,C>0$, depending only on $h$, with the following
property. Fix $0<\alpha\le c$ and take $n$ sufficiently large in terms of $h,\alpha$. All hypergraphs are on $V$, where $|V|=n$.
Let $\mathcal X_0$ and $\mathcal F$ be edge-disjoint $h$-uniform hypergraphs with
$\Delta_{h-1}(\mathcal X_0)+\Delta_{h-1}(\mathcal F)\le\alpha n$. Let $\mathcal T$ be a spanning subhypergraph of $\mathcal X_0$.

There is an $h$-uniform hypergraph $\mathcal R$ edge-disjoint from $\mathcal X_0\cup \mathcal F$ with $\Delta_{h-1}(\mathcal R)\le C\alpha n$.
For every spanning $\mathcal D_0\subseteq \mathcal X_0$ with
$\mathbf d(\mathcal D_0)=\mathbf d(\mathcal T)$, the hypergraph
$\mathcal R\sqcup(\mathcal X_0\setminus \mathcal D_0)$ has a Hamiltonian decomposition.
\end{lemma}
\begin{proof}
We first construct a collection of indexed sets, each with one or more
possible orders, and assign vertices to their auxiliary symbols. We then
complete the paths to Hamiltonian cycles using the same additional edges
for every admissible deletion $\mathcal D_0$.

\smallskip
\noindent\emph{The indexed sets and their orders.}

Apply Lemma~\ref{wrthILemRouting} to obtain $\mathcal Q_0$ and the indexed families,
and then apply Lemma~\ref{wrthILemLocalRealization} to each of these families. For each member of each family, choose one collection of orders giving the edge partition in Lemma~\ref{wrthILemLocalRealization}, even if that member is never selected for any deletion. For
each indexed set keep exactly the orders obtained in this way. Call an edge
possible if it occurs in a path determined by one of these orders.

Let $\mathcal K_i$ be the common edges in the $i$th application of
Lemma~\ref{wrthILemLocalRealization}, and put
$\mathcal K=\mathcal Q_0\sqcup\bigsqcup_i\mathcal K_i$.
The union is disjoint and avoids $\mathcal X_0$: every edge of
$\mathcal Q_0$ contains an auxiliary symbol, and every edge of
$\mathcal K_i$ contains a symbol new to that application.
The possible edges in the $i$th application form the union of
$\mathcal K_i$ and the edge sets of all members of the family. By the
construction in Lemma~\ref{wrthILemRouting}, those members contain only
edges of $\mathcal Q_0$ and $\mathcal X_0$, and every edge of
$\mathcal X_0$ occurs by part~(iii) of that lemma.
For any spanning $\mathcal D_0\subseteq\mathcal X_0$ with
$\mathbf d(\mathcal D_0)=\mathbf d(\mathcal T)$, the members selected
by Lemma~\ref{wrthILemRouting}(i) partition
$\mathcal Q_0\sqcup(\mathcal X_0\setminus\mathcal D_0)$.
The resulting paths therefore have edge sets that partition
$\mathcal K\sqcup(\mathcal X_0\setminus\mathcal D_0)$.
Taking $\mathcal D_0=\mathcal T$ shows that every edge of $\mathcal K$
is possible. Hence the set of all possible edges is precisely
$\mathcal K\sqcup\mathcal X_0$.

\smallskip
\noindent\emph{Assigning vertices.}
Each family gives $O_h(1)$ sets of bounded size, hence
$O_h(\alpha n^h)$ sets in all.
By Lemma~\ref{wrthILemLocalRealization}, the vertices of the hypergraphs in the family that belong to each set, if any, lie in a single edge of one of those hypergraphs. An auxiliary
symbol from Lemma~\ref{wrthILemRouting} occurs in only $O_h(1)$ such edges,
counting multiplicities. Symbols introduced by distinct applications of
Lemma~\ref{wrthILemLocalRealization} are disjoint.
Thus each auxiliary symbol lies in $O_h(1)$ sets.
Likewise a nonempty $S\subseteq V$ lies in at most $O_h(1)$ sets
per edge containing $S$, counted with multiplicity. For $|S|=1$ this gives
$O_h(\alpha n^{h-1})$ sets by Lemma~\ref{wrthILemRouting}(ii). For
$2\le |S|<h$ only edges of $\mathcal X_0$ contribute, each in a bounded number of members of its own family, giving
$O_h(d_{\mathcal X_0}(S))=O_h(\alpha n^{h-|S|})$ by \eqref{wrthIEqCoarseShadow}.
All bounds have constants depending only on $h$, since the family sizes
and numbers of edges per member in Lemma~\ref{wrthILemRouting} are bounded in terms of $h$.
Moreover no possible edge contained in $V$ belongs to $\mathcal F$, since such edges are precisely the edges of $\mathcal X_0$.
We may therefore apply Lemma~\ref{wrthILemEmbed}, with $\alpha$ sufficiently small and $n$ sufficiently large.

Write $\varphi(\mathcal A)$ for the hypergraph consisting of the images of the edges of $\mathcal A$.
We count the images of the sets with specified orders with multiplicity, but count each possible edge only once. The hypergraph of images of all possible edges has maximum codegree $O_h(\alpha n)$,
since each $(h-1)$-set $S$ is contained in $O_h(\alpha n)$ image sets,
counted with multiplicity, and each such set $A\supseteq S$ contains
$|A|-h+1=O_h(1)$ $h$-subsets containing $S$. The map $\varphi$ fixes every edge of $\mathcal X_0$, gives distinct images to
 distinct possible edges, and maps no possible edge to an edge of $\mathcal F$, so $\varphi(\mathcal K)$ is disjoint
from $\mathcal X_0\cup \mathcal F$.

\smallskip
\noindent\emph{Completing the paths.}
Choose any specified order on each indexed image set, independently of
$\mathcal D_0$, and regard the resulting paths as the prescribed paths.
The same edge may belong to paths on different indexed sets. Let $\mathcal F_0$ be the union of
$\mathcal F$ and the images of all possible edges, regardless of the
orders currently chosen. Choose $A_h\ge2$, depending only on $h$, so
that $\Delta_{h-1}(\mathcal F_0)\le A_h\alpha n$ and every $S$ with
$1\le |S|<h$ belongs to at most
$A_h\alpha n^{h-|S|}$ image sets, counted with multiplicity. These
bounds follow from the preceding estimates. The complete hypergraph
satisfies \eqref{wrthIEqCommon} with $p=1$ and relative error at most
$\theta/4$, as observed in Section~\ref{wrthISecRandomCompletion}. Let $B$ be the fixed bound on the
sizes of the image sets and let $c_*,C_*$ be the constants of
Corollary~\ref{wrthICorBoundedPathCompletion} for $B$ and $p=1$. Take
$\alpha$ small enough that $A_h\alpha\le c_*$ and apply the corollary
with parameter $A_h\alpha$. The new edges form a hypergraph $\mathcal Z$
with $\Delta_{h-1}(\mathcal Z)\le C_*A_h\alpha n$. It is edge-disjoint
from $\mathcal F_0$, so it contains no image of a possible edge,
including the edges of $\mathcal X_0$ and $\varphi(\mathcal K)$. Changing
the specified orders does not change the vertex set of any prescribed path,
so paths in the same collection remain vertex-disjoint. Keep the positions
of all paths and the vertices outside them fixed.
Any interval of $h$ consecutive positions containing a position of a
prescribed path other than its first or last $h-1$ positions is
contained entirely in that path: such a position has at least $h-1$
positions of the path on each side. Thus every interval corresponding
to a new edge uses only positions outside the paths or among their
first or last $h-1$ positions. These positions carry the same vertices
in all specified orders. Consequently, the completed cycles have the
same new edge set $\mathcal Z$ for every choice of specified orders.

\smallskip
\noindent\emph{The decomposition after deletion.}
Let $\mathcal R=\mathcal Z\sqcup\varphi(\mathcal K)$, which is disjoint from $\mathcal X_0\cup \mathcal F$.
For any spanning $\mathcal D_0\subseteq \mathcal X_0$ with
$\mathbf d(\mathcal D_0)=\mathbf d(\mathcal T)$, choose the orders provided for
$\mathcal D_0$ by the construction above. The edges of the resulting paths have distinct
images and partition $\varphi(\mathcal K)\sqcup(\mathcal X_0\setminus \mathcal D_0)$.
Together with $\mathcal Z$ they give the Hamiltonian cycles, decomposing
$\mathcal R\sqcup(\mathcal X_0\setminus \mathcal D_0)$. Finally,
since $\varphi(\mathcal K)\subseteq\mathcal F_0$,
\[
 \Delta_{h-1}(\mathcal R)\le \Delta_{h-1}(\mathcal Z)+\Delta_{h-1}(\mathcal F_0)
 \le (C_*+1)A_h\alpha n.
\]
Take $C=(C_*+1)A_h$. Choose $c\le1$ small enough
for Lemma~\ref{wrthILemEmbed} with the above bounds and for
$A_hc\le c_*$. The constants used to choose $A_h$ depend
only on $h$, so this choice is independent of $\alpha$ and $n$.
\end{proof}

It remains to allow deletions of different degrees. We adjoin a fixed
collection of Hamiltonian cycles. Temporarily deleting some of these
cycles together with the given subhypergraph makes the degree of the
deletion independent of its choice; the cycles can then be restored.

\begin{proof}[Proof of Lemma~\ref{wrthILemDeletion}]
Let $c_{\mathrm{bat}},C_{\mathrm{bat}}$ be the constants $c,C$ of
Lemma~\ref{wrthILemBatches} for $p=1$, and let $c_{\mathrm{fix}},C_{\mathrm{fix}}$
be the constants $c,C$ of Lemma~\ref{wrthILemFixedDegree}. Choose
\[
 c_D=\min\{c_{\mathrm{bat}},c_{\mathrm{fix}}/(1+C_{\mathrm{bat}})\}.
\]
Fix $0<\alpha\le c_D$ and let $\mathcal X,\mathcal F$ be edge-disjoint with
$\Delta_{h-1}(\mathcal X)+\Delta_{h-1}(\mathcal F)\le\alpha n$. Put
$q=\lfloor\delta(\mathcal X)/h\rfloor$. By \eqref{wrthIEqCoarseShadow},
$q\le\Delta(\mathcal X)\le\alpha n^{h-1}$. Apply Lemma~\ref{wrthILemBatches}
in the complete hypergraph with $q$ empty collections and forbidden hypergraph
$\mathcal X\cup\mathcal F$. The complete hypergraph satisfies the required
common-neighbor estimate for $p=1$ by the observation following
\eqref{wrthIEqCommon}, the path bounds are vacuous, and
$\Delta_{h-1}(\mathcal X\cup\mathcal F)\le\alpha n\le c_{\mathrm{bat}}n$.
The resulting union $\mathcal T$ of $q$ edge-disjoint Hamiltonian cycles
is $hq$-regular, is disjoint from $\mathcal X\cup\mathcal F$, and satisfies
$\Delta_{h-1}(\mathcal T)\le C_{\mathrm{bat}}\alpha n$. For $q=0$ take
$\mathcal T=\varnothing$.
Let $\mathcal X_0=\mathcal X\sqcup \mathcal T$ and $\beta=(1+C_{\mathrm{bat}})\alpha$.
Since $\Delta_{h-1}(\mathcal X_0)+\Delta_{h-1}(\mathcal F)\le\beta n$ and $\beta\le c_{\mathrm{fix}}$,
Lemma~\ref{wrthILemFixedDegree} with the regular subhypergraph $\mathcal T$ gives $\mathcal R$ edge-disjoint from
$\mathcal X_0\cup \mathcal F$ with $\Delta_{h-1}(\mathcal R)\le C_{\mathrm{fix}}\beta n$.
Thus $\mathcal Q=\mathcal X_0\sqcup\mathcal R$ contains $\mathcal X$, is edge-disjoint from $\mathcal F$, and satisfies
\[
 \Delta_{h-1}(\mathcal Q)\le\Delta_{h-1}(\mathcal X_0)+\Delta_{h-1}(\mathcal R)
 \le(1+C_{\mathrm{fix}})\beta n=C_D\alpha n,
\]
where $C_D=(1+C_{\mathrm{fix}})(1+C_{\mathrm{bat}})$.

Now let $\mathcal B\subseteq \mathcal X$ be regular of degree $hk$, where $k$ is a nonnegative integer.
Since $hk\le\delta(\mathcal X)$, we have $0\le k\le q$. Take $\mathcal T'$
to be the union of $q-k$ of the chosen cycles of $\mathcal T$.
Then $\mathcal B\sqcup\mathcal T'$ has degree $hk+h(q-k)=hq$ everywhere,
the same as $\mathcal T$. In
\[
 \mathcal Q\setminus \mathcal B=\bigl(\mathcal R\sqcup(\mathcal X_0\setminus(\mathcal B\sqcup \mathcal T'))\bigr)\sqcup \mathcal T'
\]
the two hypergraphs on the right have disjoint edge sets. The first has
a Hamiltonian decomposition by Lemma~\ref{wrthILemFixedDegree}, and the second
by the choice of $\mathcal T'$. Their decompositions together give a
Hamiltonian decomposition of $\mathcal Q\setminus\mathcal B$. This also
covers $\mathcal B=\varnothing$ and completes the proof.
\end{proof}

By Section~\ref{wrthISecAssembly}, Theorem~\ref{wrthIThmTightDecomposition} now follows,
and Section~\ref{wrthISecMainReduction} gives the two main theorems.

\section*{Acknowledgments}
We thank G.~O.~H.~Katona for many stimulating conversations on the wreath
decomposition conjecture. All figures are inspired by his talks. A major part
of this work was developed during the conference \emph{Recent Developments in
Discrete Probability} at Northwestern University and the
EXCILL~V
(Extremal Combinatorics at Illinois) summer school and conference at the
University of Illinois Urbana-Champaign. We thank both institutions and the
organizers for providing a stimulating environment. In particular, we thank
Tom Kelly and Michael Simkin for fruitful discussions and for their excellent
lectures on recent advances in design theory.

After we had completed the proofs the old-fashioned way, relying on several
results of Joos, K\"uhn and Sch\"ulke [13], we used Open AI's GPT-6  to explore
alternative arguments that would eliminate this dependence and make the paper
more self-contained. This led to substantial revisions of Sections~5--7, in
particular the proofs of Lemma~4.1 and Theorem~4.3. The revised approach
replaces fractional cycle decompositions with a direct random-walk argument,
and the path-completion machinery of Joos, K\"uhn and Sch\"ulke with an
argument based on random permutations and Hall's theorem. The weighted
matching theorem of Ehard, Glock and Joos remains a principal external
ingredient. We also used ChatGPT to improve the exposition. The author
assumes full responsibility for the content and correctness of the paper.

\end{document}